\documentclass[11pt, reqno]{amsart}
\usepackage{amssymb}
\usepackage{bbm}
\usepackage{amsfonts}
\usepackage{amsmath}
\usepackage{leftidx}
\usepackage{extarrows}
\usepackage[all]{xy}
\usepackage{cases}
\usepackage{txfonts}
\usepackage{mathrsfs}
\usepackage{epic}
\usepackage{dsfont}
\numberwithin{equation}{section}

\newtheorem{proposition}{Proposition}[section]
\newtheorem{lemma}[proposition]{Lemma}
\newtheorem{corollary}[proposition]{Corollary}
\newtheorem{theorem}[proposition]{Theorem}

\theoremstyle{definition}

\DeclareMathOperator{\coker}{coker}

\def\<{\leqslant}
\def\>{\geqslant}

\date{}

\begin{document}
\title[The Gamma invariant for the Drinfeld double of the Taft algebra]{The Benson-Symonds invariant for the Drinfeld double of the Taft algebra}
\author{Xinru Zhang}
\address{Department of Mathematics $\&$ Statistics, University of Hasselt/School of Mathematical Science, Yangzhou University,Yangzhou 225002, China}
\email{xinru.zhang@uhasselt.be}
\author{Libin Li}
\address{School of Mathematical Science, Yangzhou University,
	Yangzhou 225002, China}
\email{lbli@yzu.edu.cn}
\author{Yinhuo Zhang}
\address{Department of Mathematics $\&$  Statistics, University of Hasselt, Universitaire Campus, 3590 Diepenbeek, Belgium}
\email{yinhuo.zhang@uhasselt.be}

\begin{abstract}
In this paper, we completely classify the representation ideals and explicitly compute the associated gamma invariants for the Green rings of the Drinfeld double $D(H_n(q))$ of the Taft algebra, the small quantum group $\overline{U}_q = \overline{U}_q(\mathfrak{sl}_2)$, and the small quasi-quantum group $\widetilde{U}_q$ over an algebraically closed field $\mathbf{k}$. For $D(H_n(q))$ with $q$ a primitive $n$-th root of unity ($n \geq 2$), we prove that every representation ideal $I_{\mathfrak{x}}$ of $r(D(H_n(q)))$ is uniquely determined by a subset $\Theta \subseteq \overline{\mathbf{k}}$ and a family of suprema $\mathbf{s} = (s_\lambda)_{\lambda \in \Theta}$ with $s_\lambda \in \mathbb{N} \cup \{\infty\}$, consisting of the projective ideal together with all band classes $M_t(l,r,\lambda c_l)$ for $\lambda \in \Theta$ and $1 \leq t \leq s_\lambda$, where $c_l = q^{1-l}(l)_q$.

Setting $d_l := \sin(l\pi/n)/\sin(\pi/n)$, we determine the gamma invariant $\gamma_{\mathfrak{x}}$ relative to an arbitrary representation ideal $I_{\mathfrak{x}}$, proving that $\gamma_{\mathfrak{x}}(\Omega^a V(l,r)) = d_l$ for all string modules (including simple modules), independent of both the syzygy degree and the choice of $I_{\mathfrak{x}}$, and that $\gamma_{\mathfrak{x}}(M_t(l,r,\eta)) = 2d_l$ for all band classes outside $I_{\mathfrak{x}}$. Moreover, we show that $\gamma_{\mathfrak{x}}$ is a unital semiring homomorphism if and only if at most one normalized parameter has finitely many associated band classes in $I_{\mathfrak{x}}$. By establishing explicit restriction formulas for the natural map $\rho \colon r(D(H_n(q))) \to r(H_n(q))$ induced by restriction to the Taft subalgebra, we also identify a unique representation ideal $I_u$ such that $\gamma_u = \gamma_{\operatorname{max}}^\circ \circ \rho$ on the non-negative cone of $r(D(H_n(q)))$.

Finally, in characteristic $0$ with $n > 2$ odd, we extend these results to the small quantum group $\overline{U}_q = U_q(\mathfrak{sl}_2)/(E^n, F^n, K^n - 1)$ and the $n^4$-dimensional small quasi-quantum group $\widetilde{U}_q = U_q(\mathfrak{sl}_2)/(E^n, F^n, K^{n^2} - 1)$. We obtain an analogous classification of representation ideals and identical gamma growth formulas for all finite-dimensional modules of $\overline{U}_q$, and show that the representation ideals and gamma invariants of $\widetilde{U}_q$ follow directly by adjoining its additional family of simple projective modules.
\end{abstract}

\maketitle

\section*{Introduction}\label{sec:intro}
The Green ring $r(H)$ of a finite-dimensional Hopf algebra $H$ encodes the direct-sum decompositions and tensor product rules of its module category. In non-semisimple module categories, tensor powers typically contain large projective summands. To measure the exponential growth of the non-projective core of $M^{\otimes m}$, Benson and Symonds originally introduced the gamma invariant for representations of finite groups \cite{non-projective part}. Benson subsequently formalized this invariant via commutative Banach algebras, interpreting the asymptotic growth as a spectral radius and generalizing the construction by replacing the projective ideal with an arbitrary representation ideal \cite{Modular representation theory}. A representation ideal is defined as an ideal of the Green ring spanned by some indecomposable classes and closed under duality. This general formulation was later extended to finite-dimensional Hopf algebras \cite{gamma invariants}. For an arbitrary representation ideal $I_{\mathfrak{x}}$ and any non-negative element $x \in r(H)_{\geq 0}$, let $\operatorname{core}_{\mathfrak{x}}(x)$ be the element obtained by removing all indecomposable summands belonging to $I_{\mathfrak{x}}$. The associated gamma growth is explicitly defined as
$$ \gamma_{\mathfrak{x}}(x) := \lim_{m \to \infty} \sqrt[m]{\dim_{\mathbf{k}}(\operatorname{core}_{\mathfrak{x}}(x^m))}. $$
This generalization allows one to study how asymptotic tensor growth varies depending on the chosen class of negligible summands.

Explicit computations of gamma invariants remain relatively scarce due to the high computational complexity. For symmetric groups, the invariant has been determined for ordinary and signed permutation modules \cite{Upadhyay}, for twisted Foulkes modules in odd characteristic \cite{Hall-Upadhyay}, and for all indecomposable non-projective modules over $F\mathfrak{S}_p$ \cite{Kua-Lim}. Apart from the specific Hopf algebra examples considered in \cite{gamma invariants}, existing calculations primarily focus on the classical projective core over finite-dimensional Hopf algebras. Consequently, the dependence of the gamma invariant relative to arbitrary representation ideals remains largely unexplored for both group algebras and finite-dimensional Hopf algebras.

A central problem in this theory is to understand the complete structure of representation ideals and the precise behavior of their associated gamma invariants. Although the representation theory and Green rings of Hopf algebras related to the Taft algebra have been extensively studied \cite{Chen-Taft algebras, Cibils Quiver, Krop-Radford, Li1, Wang-Li-Zhang, Wang1}, a comprehensive understanding of their asymptotic invariants remains incomplete. As a baseline, the underlying Taft algebra $H_n(q)$ presents a much simpler case: it has a unique representation ideal $I_{\operatorname{max}}^{\circ}$, and its associated gamma invariant $\gamma_{\operatorname{max}}^\circ$ evaluates to the Frobenius-Perron dimension in the corresponding quotient ring \cite{gamma invariants}. This yields the explicit formula $\gamma_{\operatorname{max}}^\circ(M(l,r)) = \sin(l\pi/n)/\sin(\pi/n)$ for the standard basis elements. In contrast, the quasitriangular Hopf algebra $D(H_n(q))$ possesses a commutative Green ring and a significantly richer ideal structure, making its invariants much more intricate to analyze. In this paper, we resolve this complexity by completely determining the representation ideals and associated gamma invariants for the Drinfeld double $D(H_n(q))$ over an algebraically closed field $\mathbf{k}$, where $q$ is a primitive $n$-th root of unity and $n \geq 2$.

The paper is organized as follows. Section 1 reviews the foundational concepts of Green rings, representation ideals, gamma invariants, and the representation theory of the Taft algebra, establishing the necessary theoretical background for our analysis.

In Section 2, based on the classification of indecomposable modules and their tensor product decompositions \cite{Chen-class,  Chen-DH4, Chen-decomposition}, we classify the representation ideals of the Green ring $r(D(H_n(q)))$. We prove that every representation ideal $I_{\mathfrak{x}}$ is uniquely determined by a parameter subset $\Theta \subseteq \overline{\mathbf{k}}$ and a sequence of index suprema $\mathbf{s}=(s_\lambda)_{\lambda \in \Theta}$ with $s_\lambda \in \mathbb{N} \cup \{\infty\}$. Specifically, aside from the projective modules, $I_{\mathfrak{x}}$ is spanned exactly by the band classes $M_t(l,r,\lambda c_l)$ satisfying $\lambda \in \Theta$ and $1 \leq t \leq s_\lambda$, where $c_l = q^{1-l}(l)_q$.

In Section 3 we investigates how $D(H_n(q))$-modules decompose upon restriction to the Taft subalgebra $H_n(q)$. This restriction induces a natural map $\rho \colon r(D(H_n(q))) \to r(H_n(q))$ between their respective Green rings. We obtain explicit decomposition formulas for these restrictions, which provide a structural bridge between the two module categories and are crucial for linking the asymptotic invariants of the Drinfeld double to those of the underlying Taft algebra.

In Section 4 we explicitly computes the gamma invariant $\gamma_{\mathfrak{x}}$ relative to an arbitrary representation ideal $I_{\mathfrak{x}}$. Setting $d_l := \sin(l\pi/n)/\sin(\pi/n)$, we prove that $\gamma_{\mathfrak{x}}(\Omega^a V(l,r)) = d_l$ for all string modules, including simple modules. This value is remarkably independent of both its syzygy degree and the choice of $I_{\mathfrak{x}}$. For band classes outside $I_{\mathfrak{x}}$, we show that $\gamma_{\mathfrak{x}}(M_t(l,r,\eta)) = 2d_l$. Furthermore, we establish a precise criterion for $\gamma_{\mathfrak{x}}$ to be a unital semiring homomorphism, showing that this holds if and only if at most one normalized parameter has a finite number of associated band classes in $I_{\mathfrak{x}}$. We conclude by describing the representation ideal $I_{u} := I_{\operatorname{proj}} \oplus \sum_{\eta \in \mathbf{k}} \mathbb{Z}\{M_s(l,r,\eta) \mid 1 \leq l < n, r \in \mathbb{Z}_n, s \geq 1\}$. We show that $I_u$ is the unique representation ideal satisfying the relation $\gamma_{u} = \gamma_{\operatorname{max}}^\circ \circ \rho$ on the non-negative elements of the Green ring, where $\gamma_{\operatorname{max}}^\circ$ is the gamma invariant relative to the unique representation ideal of $H_n(q)$.

Finally, in Section~\ref{5}, we investigate the gamma invariants of the small quantum group $\overline{U}_q = \overline{U}_q(\mathfrak{sl}_2)$ and the small quasi-quantum group $\widetilde{U}_q$ over an algebraically closed field $\mathbf{k}$ of characteristic $0$, where $n > 2$ is an odd integer. Since $\overline{U}_q$ is a quotient Hopf algebra of the Drinfeld double of the Taft algebra $H_n(q)$, the representation theories of both $\overline{U}_q$ and $\widetilde{U}_q$ are closely related to that of the Drinfeld double, allowing us to classify all representation ideals and compute the gamma invariants of their Green rings. For $\overline{U}_q = U_q(\mathfrak{sl}_2)/(E^n, F^n, K^n - 1)$, every representation ideal uniquely takes the form
\[
  \overline{I}_{\Theta,\mathbf{s}} = \overline{I}_{\operatorname{proj}} \oplus \sum_{\lambda \in \Theta} \mathbb{Z}\{M_t(l,\lambda c_l) \mid 1 \le l \le n-1, \, 1 \le t \le s_\lambda\},
\]
where $\overline{I}_{\operatorname{proj}} = \mathbb{Z}\{V_n, P_l \mid 1 \le l \le n-1\}$, $\Theta \subseteq \overline{\mathbf{k}}$, $s_\lambda \in \mathbb{N} \cup \{\infty\}$, and $c_l = q^{2(1-l)}(l)_{q^2}$. Relative to any such ideal $\overline{I}_{\Theta,\mathbf{s}} = \overline{I}_{\mathfrak{x}}$, the gamma growth of the remaining indecomposable modules is given by $ \overline{\gamma}_{\mathfrak{x}}(\Omega^s V_l) = \frac{\sin(l\pi/n)}{\sin(\pi/n)}$ for $1 \le l \le n-1$ and $s \in \mathbb{Z}$, and $\overline{\gamma}_{\mathfrak{x}}(M_s(l,\eta)) = 2\frac{\sin(l\pi/n)}{\sin(\pi/n)}$ for band modules $M_s(l,\eta) \notin I_{\Theta,\mathbf{s}}$. For the $n^4$-dimensional quasi-Hopf algebra $\widetilde{U}_q = U_q/(E^n, F^n, K^{n^2}-1)$, the indecomposable modules consist precisely of those pulled back from $\overline{U}_q$ together with a family of simple projective modules $\mathbf{V}(t,r)$ ($1 \le t \le n-1$, $r \in \mathbb{Z}_n$). Consequently, the representation ideals of $r(\widetilde{U}_q)$ are obtained simply by adjoining the modules $\mathbf{V}(t,r)$ to those of $r(\overline{U}_q)$, and the gamma values of the remaining indecomposable $\widetilde{U}_q$-modules coincide with those of $\overline{U}_q$.

\section{Preliminaries}\label{1}
Throughout this paper, let $\mathbf{k}$ denote an algebraically closed field and let $H$ be a finite-dimensional non-semisimple Hopf algebra over $\mathbf{k}$. From Section~2 onward, we restrict our attention to the Drinfeld double $D(H_n(q))$ of the Taft algebra $H_n(q)$. Unless otherwise stated, all modules are assumed to be finite-dimensional left $H$-modules. For a positive integer $s$ and a module $M$, we write $sM$ for the direct sum of $s$ copies of $M$. Let $\mathbb{Z}$ denote the set of integers, $\mathbb{Z}^* := \mathbb{Z} \setminus \{0\}$ the set of non-zero integers, and $\mathbb{Z}_n := \mathbb{Z}/n\mathbb{Z}$. For standard facts on Hopf algebras, we refer the reader to \cite{Hopf-action, Kassel-QuantumGroups}.

Let $\operatorname{mod}(H)$ denote the category of finite-dimensional left $H$-modules. The \emph{Green ring} $r(H)$ of $H$ is the abelian group generated by the isomorphism classes $[V]$ of objects in $\operatorname{mod}(H)$ subject to the relations $[U \oplus V] = [U] + [V]$. Equipped with the multiplication $[U][V] := [U \otimes V]$, $r(H)$ is an associative ring with multiplicative identity $\mathbf{1} := [\mathbf{k}]$. As an abelian group, $r(H)$ is free with $\mathbb{Z}$-basis $\operatorname{ind}(H) = \{[M_i]\}_{i \in \mathfrak{I}}$, where $\mathfrak{I}$ indexes the isomorphism classes of all indecomposable left $H$-modules. For simplicity, we write $x_i := [M_i]$, and for any $x \in r(H)$, we let $[x : x_i]$ denote the coefficient (multiplicity) of $x_i$ in the basis expansion of $x$.

Since $H$ is a finite-dimensional $\mathbf{k}$-algebra, every module $M \in \operatorname{mod}(H)$ admits a projective cover $p \colon P(M) \twoheadrightarrow M$ and an injective envelope $i \colon M \hookrightarrow I(M)$ \cite{Auslander1}. The first \emph{syzygy} of $M$ is defined as $\Omega(M) := \ker p$, and the higher syzygies are defined inductively by $\Omega^m(M) := \Omega(\Omega^{m-1}(M))$ for $m \ge 2$. Dually, the first \emph{cosyzygy} of $M$ is defined as $\Omega^{-1}(M) := \operatorname{coker} i \cong I(M)/i(M)$, with higher cosyzygies given inductively by $\Omega^{-m}(M) := \Omega^{-1}(\Omega^{-(m-1)}(M))$ for $m \ge 2$. By convention, $\Omega^0(M) := M$. Up to isomorphism, both the syzygies and cosyzygies of $M$ are independent of the choices of projective covers and injective envelopes.

Following \cite{Modular representation theory}, an ideal $I_{\mathfrak{x}}$ of $r(H)$ is called a \emph{representation ideal} if it is spanned as a $\mathbb{Z}$-submodule by $\{x_i\}_{i \in \mathfrak{x}}$ for some non-empty proper subset $\mathfrak{x} \subsetneq \mathfrak{I}$ and is closed under the duality operator $(-)^* = \operatorname{Hom}_{\mathbf{k}}(-, \mathbf{k})$. The \emph{projective ideal} $I_{\operatorname{proj}}$, spanned by the isomorphism classes of all indecomposable projective left $H$-modules, is the unique minimal representation ideal of $r(H)$. Define
\[
  \mathcal{P}_+ := \mathbb{Z}\{ x_i \mid i \in \mathfrak{I},\; [x_i x_i^* : \mathbf{1}] = 0 \} \quad \text{and} \quad \mathcal{P}_- := \mathbb{Z}\{ x_i \mid i \in \mathfrak{I},\; [x_i^* x_i : \mathbf{1}] = 0 \}.
\]
Let $I_{\operatorname{max}}$ denote the maximal representation ideal of $r(H)$. By \cite{gamma invariants}, if $\mathcal{P}_+ = \mathcal{P}_-$, then both necessarily coincide with $I_{\operatorname{max}}$. For any representation ideal $I_{\mathfrak{x}}$, we write $R_{\mathfrak{x}} := r(H)/I_{\mathfrak{x}}$ for the corresponding quotient ring, and in particular
\[
  R_{\operatorname{max}} := r(H)/I_{\operatorname{max}} \quad \text{and} \quad R_{\operatorname{proj}} := r(H)/I_{\operatorname{proj}}.
\]

We next recall the definition of the gamma invariant from \cite{non-projective part, gamma invariants}. Let $r(H)_{\geq 0}$ be the subset of elements in $r(H)$ with non-negative coefficients. Any $x \in r(H)_{\geq 0}$ decomposes uniquely as $x = x' + x''$, where $x' = \sum_{i \in \mathfrak{I} \setminus \mathfrak{x}} a_i x_i$ and $x'' = \sum_{i \in \mathfrak{x}} a_i x_i$. The \emph{core} of $x$ relative to $I_{\mathfrak{x}}$ is defined as $\operatorname{core}_{\mathfrak{x}}(x) := x'$, and the associated \emph{core-dimension sequence} $(c_m^{\mathfrak{x}}(x))_{m \ge 1}$ is given by $c_m^{\mathfrak{x}}(x) := \dim_{\mathbf{k}}(\operatorname{core}_{\mathfrak{x}}(x^m))$. The \emph{gamma invariant} (or Benson-Symonds invariant) of $x$ relative to $I_{\mathfrak{x}}$ is defined by
\[
  \gamma_{\mathfrak{x}}(x) := \limsup_{m \to \infty} \sqrt[m]{c_m^{\mathfrak{x}}(x)}.
\]
By \cite{gamma invariants}, this limit superior is in fact a limit, so that $\gamma_{\mathfrak{x}}(x) = \lim_{m \to \infty} \sqrt[m]{c_m^{\mathfrak{x}}(x)}$. We denote by $\gamma_{\operatorname{proj}}$ and $\gamma_{\operatorname{max}}$ the gamma invariants associated with $I_{\operatorname{proj}}$ and $I_{\operatorname{max}}$, respectively.

Finally, we recall the Taft algebra and its representations. Fix an integer $n \ge 2$ and let $q \in \mathbf{k}$ be a primitive $n$-th root of unity. The \emph{Taft algebra} $H_n(q)$ is the $n^2$-dimensional Hopf algebra generated by $g$ and $h$ subject to the relations $g^n = 1$, $h^n = 0$, and $gh = qhg$, with $\mathbf{k}$-basis $\{g^i h^j \mid 0 \le i, j \le n-1\}$ \cite{Chen-Taft algebras}. Its coalgebra structure and antipode are given by
\begin{align*}
    \Delta(g) &= g \otimes g, & \epsilon(g) &= 1, & S(g) &= g^{-1} = g^{n-1}, \\
    \Delta(h) &= 1 \otimes h + h \otimes g, & \epsilon(h) &= 0, & S(h) &= -qg^{n-1}h.
\end{align*}
There are precisely $n^2$ isomorphism classes of finite-dimensional indecomposable left $H_n(q)$-modules, denoted by $M(l, i)$ for $1 \le l \le n$ and $i \in \mathbb{Z}_n$. Each $M(l, i)$ has dimension $l$ and admits a standard $\mathbf{k}$-basis $\{w_1, \dots, w_l\}$ on which the generators act by
\[
  g \cdot w_j = q^{-i+j-1} w_j \quad (1 \le j \le l), \qquad 
  h \cdot w_j = \begin{cases} w_{j+1}, & 1 \le j \le l-1, \\ 0, & j = l. \end{cases}
\]
In particular, $M(l,i)$ is simple if and only if $l = 1$, and projective if and only if $l = n$. The tensor product decompositions of these indecomposable modules are recalled in the following lemma \cite{Chen-Taft algebras}.

\begin{lemma}\label{lem:Taft-module}
Let $1 \le l, l' \le n$ and $r, r' \in \mathbb{Z}_n$, and set $l_1 = \min\{l, l'\}$ and $l_2 = \max\{l, l'\}$.
\begin{enumerate}
    \item[(1)] If $l + l' \le n$, then
    \begin{equation}\tag{1.1}\label{eq:1.1}
        M(l, r) \otimes M(l', r') \cong \bigoplus_{i=1}^{l_1} M(|l - l'| - 1 + 2i, r + r' + i - l_1).
    \end{equation}

    \item[(2)] If $l + l' > n$, then
    \begin{equation}\tag{1.2}\label{eq:1.2}
    \begin{split}
        M(l, r) \otimes M(l', r') &\cong \Biggl( \bigoplus_{i=1}^{l+l'-n} M(n, r + r' + 1 - i) \Biggr) \\
        &\quad \oplus \Biggl( \bigoplus_{i=1}^{n-l_2} M(|l - l'| - 1 + 2i, r + r' + i - l_1) \Biggr),
    \end{split}
    \end{equation}
    where the second direct sum is understood to be zero if $n - l_2 < 1$.
\end{enumerate}
\end{lemma}

\section{Representation ideals of $r(D(H_n(q)))$}\label{2}
The Drinfeld double $D(H_n(q))$ of the Taft algebra is isomorphic to the Hopf algebra $H_n(1, q)$ \cite{Chen-class, Chen-decomposition}. For convenience, we denote $H_n(1, q)$ by $H$ and identify $D(H_n(q))$ with $H$ throughout the remainder of this paper, unless otherwise stated. Let $r(H)$ denote the Green ring of $H$, with $\mathbb{Z}$-basis $\{x_i\}_{i \in \mathfrak{I}}$ consisting of the isomorphism classes of indecomposable left $H$-modules. As an algebra, $H$ is generated by elements $a, b, c$, and $d$ subject to the relations
\[
\begin{aligned}
a^n &= 0, & b^n &= 1, & c^n &= 1, & d^n &= 0, & bc &= cb, \\
ba &= qab, & db &= qbd, & ca &= qac, & dc &= qcd, & da - qad &= 1 - bc.
\end{aligned}
\]
It is a non-semisimple Hopf algebra of dimension $n^4$ with $\mathbf{k}$-basis $\{a^i b^j c^l d^k \mid 0 \leq i, j, l, k \leq n-1\}$. Its coalgebra structure and antipode are given by
\begin{align*}
    \Delta(a) &= a \otimes b + 1 \otimes a, & \epsilon(a) &= 0, & S(a) &= -ab^{-1}, \\
    \Delta(b) &= b \otimes b, & \epsilon(b) &= 1, & S(b) &= b^{-1}, \\
    \Delta(c) &= c \otimes c, & \epsilon(c) &= 1, & S(c) &= c^{-1}, \\
    \Delta(d) &= d \otimes c + 1 \otimes d, & \epsilon(d) &= 0, & S(d) &= -dc^{-1}.
\end{align*}

Following \cite{Chen-class, Chen-decomposition}, the finite-dimensional indecomposable left $H$-modules are classified up to isomorphism as follows:
\begin{itemize}
    \item[(1)] \emph{Simple modules} $V(l, r)$ for $1 \le l \le n$ and $r \in \mathbb{Z}_n$. Each $V(l, r)$ admits a standard $\mathbf{k}$-basis $\{v_1, \dots, v_l\}$ with actions
    \[
    \begin{aligned}
    av_i &= \begin{cases} v_{i+1}, & 1 \le i < l, \\ 0, & i = l, \end{cases} & bv_i &= q^{r+i-1}v_i, \quad 1 \le i \le l, \\
    dv_i &= \begin{cases} 0, & i = 1, \\ \alpha_{i-1}(l)v_{i-1}, & 1 < i \le l, \end{cases} & cv_i &= q^{i-r-l}v_i, \quad 1 \le i \le l,
    \end{aligned}
    \]
    where $\alpha_i(l) = (i)_q(1 - q^{i-l})$ and $(i)_q = \frac{q^i - 1}{q - 1}$. The modules $V(n, r)$ are both projective and injective.

    \item[(2)] \emph{Non-simple projective modules} $P(l, r)$ for $1 \le l < n$ and $r \in \mathbb{Z}_n$, which are the projective covers and injective envelopes of $V(l, r)$. Each $P(l, r)$ has Loewy length $3$, with $\operatorname{soc}(P(l, r)) = \operatorname{rad}^2(P(l, r)) \cong P(l, r)/\operatorname{rad}(P(l, r)) \cong V(l, r)$ and $\operatorname{rad}(P(l, r))/\operatorname{rad}^2(P(l, r)) \cong 2V(n-l, r+l)$.

    \item[(3)] \emph{String modules} $\Omega^s V(l, r)$ and $\Omega^{-s} V(l, r)$ for $1 \le l < n$, $r \in \mathbb{Z}_n$, and $s \ge 1$. These arise as the syzygies and cosyzygies in the minimal projective and injective resolutions of $V(l, r)$, respectively:
    \[
      \cdots \longrightarrow 3P(l, r) \longrightarrow 2P(n-l, r+l) \longrightarrow P(l, r) \longrightarrow V(l, r) \longrightarrow 0,
    \]
    \[
      0 \longrightarrow V(l, r) \longrightarrow P(l, r) \longrightarrow 2P(n-l, r+l) \longrightarrow 3P(l, r) \longrightarrow \cdots.
    \]

    \item[(4)] \emph{Band modules} $M_s(l, r, \eta)$ for $1 \le l < n$, $r \in \mathbb{Z}_n$, $s \ge 1$, and $\eta \in \overline{\mathbf{k}} := \mathbf{k} \cup \{\infty\}$, with the convention $\alpha \infty = \infty \alpha = \infty$ for all $0 \ne \alpha \in \mathbf{k}$. Each band module has a standard $\mathbf{k}$-basis $\{v_{i,j} \mid 1 \le i \le n,\, 1 \le j \le s\}$ with actions $b v_{i,j} = q^{r+l+i-1} v_{i,j}$ and $c v_{i,j} = q^{i-r} v_{i,j}$. The actions of $a$ and $d$ are given by:

    \vspace{1mm}
    \noindent\emph{Case $\eta = \infty$:}
    \[
      a v_{i,j} =
      \begin{cases}
        v_{i+1,j-1}, & i = n - l, \\
        0, & i = n, \\
        v_{i+1,j}, & \text{otherwise},
      \end{cases}
      \qquad
      d v_{i,j} =
      \begin{cases}
        v_{n,j}, & i = 1, \\
        \alpha_{i-1}(n-l)v_{i-1,j}, & 1 < i \le n,
      \end{cases}
    \]
    where $v_{n-l+1,0} := 0$.

    \vspace{1.5mm}
    \noindent\emph{Case $\eta \in \mathbf{k}$:}
    \[
      a v_{i,j} =
      \begin{cases}
        v_{i+1,j}, & 1 \le i < n, \\
        0, & i = n,
      \end{cases}
      \qquad
      d v_{i,j} =
      \begin{cases}
        v_{n,j-1} + \eta q^l v_{n,j}, & i = 1, \\
        \alpha_{i-1}(n-l)v_{i-1,j}, & 1 < i \le n,
      \end{cases}
    \]
    where $v_{n,0} := 0$.
\end{itemize}

Since $H$ is a quasitriangular Hopf algebra, its Green ring $r(H)$ is commutative. By \cite{Chen-decomposition}, the duals and tensor product decompositions of indecomposable $H$-modules are given as follows.

\begin{lemma}\label{lem:duality_isomorphisms}
Let $r \in \mathbb{Z}_{n}$. The duality functor $(-)^*$ on $\operatorname{mod}(H)$ satisfies the following isomorphisms:
\begin{enumerate}
\item For simple modules with $1 \le l \le n$, $V(l,r)^{*} \cong V(l,1-l-r)$.
\item For $1 \le l < n$, $m, s \ge 1$, and $\eta \in \overline{\mathbf{k}}$, we have:
\begin{itemize}
\item $P(l,r)^{*} \cong P(l,1-l-r)$,
\item $(\Omega^{\pm m}V(l,r))^{*} \cong \Omega^{\mp m}V(l,1-l-r)$,
\item $M_{s}(l,r,\eta)^{*} \cong M_{s}(n-l,1-r,-\eta q^{l})$.
\end{itemize}
\end{enumerate}
\end{lemma}

\begin{lemma}\label{lem:decomposition}
For $1 \le l, l' < n$, $r, r' \in \mathbb{Z}_{n}$, and $s \ge 1$, set $l_1 = \min\{l, l'\}$, $l_2 = \max\{l, l'\}$, $i_{\min} = \max\{0, l+l'-n\}$, and $i_{\max} = \min\{l+l', n\}-1$. Let $(\operatorname{proj})$ denote the projective direct summand of the corresponding module, and adopt the convention $\Omega^0 V(l,r) = V(l,r)$. For $\eta \in \overline{\mathbf{k}}$, define
\begin{align*}
    S_1^{\eta}(l,r;l',r') &= \bigoplus_{i=i_{\min}}^{l_1-1} M_s \bigg( l+l'-1-2i, \, r+r'+i, \, \eta q^{2i-l+1} \frac{(l+l'-1-2i)_q}{(l')_q} \bigg), \\
    S_2^{\eta}(l,r;l',r') &= \bigoplus_{i=l_2}^{i_{\max}} M_s \bigg( n+l+l'-1-2i, \, r+r'+i, \, -\eta q^{l'} \frac{(2i-l-l'+1)_q}{(l')_q} \bigg).
\end{align*}
Then the following tensor product decompositions hold:
\begin{enumerate}
    \item For $a, b \in \mathbb{Z}$,
    \begin{equation}\label{eq:string_string}
      \Omega^a V(l, r) \otimes \Omega^b V(l', r')
      \cong \bigoplus_{i=i_{\min}}^{l_1-1} \Omega^{a+b} V(l+l'-1-2i, r+r'+i) \oplus (\operatorname{proj}).
    \end{equation}
    \item For $a \in \mathbb{Z}$ and $\eta \in \overline{\mathbf{k}}$,
    \begin{equation}\label{eq:string_band}
      \Omega^a V(l,r) \otimes M_s(l', r', \eta)
      \cong
      \begin{cases}
        S_1^{\eta}(l,r;l',r') \oplus (\operatorname{proj}), & \text{if } a \text{ is even}, \\
        S_2^{\eta}(l,r;l',r') \oplus (\operatorname{proj}), & \text{if } a \text{ is odd}.
      \end{cases}
    \end{equation}
    \item For $m \ge s \ge 1$ and $\alpha, \eta \in \overline{\mathbf{k}}$,
    \begin{equation}\label{eq:band_band}
    \begin{aligned}
      &M_m(l, r, \alpha) \otimes M_s(l', r', \eta) \\
      &\cong
      \begin{cases}
        (\operatorname{proj}), & \text{if } \alpha q^{1-l'}(l')_q \neq \eta q^{1-l}(l)_q, \\[0.5em]
        S_1^{\eta}(l,r;l',r') \oplus S_2^{\eta}(l,r;l',r') \oplus (\operatorname{proj}), & \text{if } \alpha q^{1-l'}(l')_q = \eta q^{1-l}(l)_q.
      \end{cases}
      \end{aligned}
    \end{equation}
\end{enumerate}
\end{lemma}

For simplicity, we identify a module with its isomorphism class in $r(H)$ whenever no confusion can arise.

\begin{lemma}\label{lem:special ideals}
In the Green ring $r(H)$, the projective and maximal representation ideals are given by
\begin{align*}
    I_{\operatorname{proj}} &= \mathbb{Z}\{V(n,r), P(l,r) \mid 1 \le l < n, \, r \in \mathbb{Z}_n\}, \\
    I_{\operatorname{max}} &= \mathbb{Z}\{V(n,r), P(l,r), M_s(l,r, \eta) \mid 1 \le l < n, \, r \in \mathbb{Z}_n, \, s \geq 1, \, \eta \in \overline{\mathbf{k}}\}.
\end{align*}
\end{lemma}

\begin{proof}
The description of $I_{\operatorname{proj}}$ follows immediately from the classification of indecomposable modules. By Lemma~\ref{lem:duality_isomorphisms}, for any band module $M = M_{s}(l,r,\eta)$ of $I_{\operatorname{max}}$, we have $M^{*} \cong M_{s}(n-l,1-r,-\eta q^{l})$, and \eqref{eq:band_band} implies that the trivial module $\mathbf{1} = V(1,0)$ never appears as a direct summand of $M \otimes M^*$. On the other hand, for any string or simple module $\Omega^a V(l, r)$ with $a \in \mathbb{Z}$ and $1 \le l < n$, Lemma~\ref{lem:duality_isomorphisms} and \eqref{eq:string_string} show that $\mathbf{1}$ occurs as a direct summand of $\Omega^a V(l, r) \otimes (\Omega^a V(l, r))^*$. Since $r(H)$ is commutative, it follows that $\mathcal{P}_+ = \mathcal{P}_- = I_{\operatorname{max}}$ consists precisely of the projective and band classes, while $\Omega^a V(l, r) \notin I_{\operatorname{max}}$.
\end{proof}

To classify all representation ideals of $r(H)$, we examine the tensor product decompositions of band modules in more detail. Set $c_l := q^{1-l}(l)_q$. For any band module $M_t(l, r, \eta)$ over $H$, we call $t$ its \emph{band index} and $\eta / c_l \in \overline{\mathbf{k}}$ its \emph{normalized parameter}.

\begin{lemma}\label{lem:special-decomposition}
The tensor product decompositions of band modules satisfy the following properties:
\begin{enumerate}
    \item[(1)] The tensor product $M_m(l, r, \alpha) \otimes M_s(l', r', \eta)$ contains band summands if and only if the two factors have the same normalized parameter. Moreover, the non-projective part of the tensor product of a band module with any non-projective indecomposable module is a direct sum of band modules.
    \item[(2)] Assume $m \ge s \ge 1$ and $a \in \mathbb{Z}$. Every band summand of $M_m(l, r, \alpha) \otimes M_s(l', r', \eta)$ or $\Omega^a V(l, r) \otimes M_s(l', r', \eta)$ has band index $s$ and normalized parameter $\eta / c_{l'}$.
\end{enumerate}
\end{lemma}

\begin{proof}
Part~(1) follows directly from Lemma~\ref{lem:decomposition}. For Part~(2), equations~\eqref{eq:string_band} and \eqref{eq:band_band} show that every band summand of these tensor products appears in either $S_1^{\eta}(l, r; l', r')$ or $S_2^{\eta}(l, r; l', r')$, and by definition all such summands have band index $s$.

For a band summand in $S_1^{\eta}(l, r; l', r')$, let $u_i = l + l' - 1 - 2i$ and $\beta_i = \eta q^{2i-l+1}\frac{(u_i)_q}{(l')_q}$. Its normalized parameter is
\[
  \frac{\beta_i}{c_{u_i}} = \frac{\eta q^{2i-l+1}(u_i)_q}{(l')_q (u_i)_q q^{1-u_i}} = \frac{\eta q^{2i-l+u_i}}{(l')_q} = \frac{\eta q^{l'-1}}{(l')_q} = \frac{\eta}{c_{l'}}.
\]

For a band summand in $S_2^{\eta}(l, r; l', r')$, let $v_i = 2i - l - l' + 1$, $w_i = n - v_i$, and $\delta_i = -\eta q^{l'}\frac{(v_i)_q}{(l')_q}$. Since $q^n = 1$, we have $(w_i)_q = \frac{1-q^{-v_i}}{1-q} = -q^{w_i}(v_i)_q$, and hence
\[
  \frac{\delta_i}{c_{w_i}} = -\frac{\eta q^{l'+w_i-1}}{(l')_q} \frac{(v_i)_q}{(w_i)_q} = \frac{\eta q^{l'-1}}{(l')_q} = \frac{\eta}{c_{l'}}.
\]
\end{proof}

\begin{theorem}\label{thm:representation-ideals}
Every representation ideal of $r(H)$ takes the unique form
\[
  I_{\Theta,\mathbf{s}} = I_{\operatorname{proj}} \oplus \sum_{\lambda \in \Theta} \mathbb{Z} \{ M_t(l,r,\lambda c_l) \mid 1 \leq l < n, \, r \in \mathbb{Z}_n, \, 1 \leq t \leq s_\lambda \},
\]
for some subset $\Theta \subseteq \overline{\mathbf{k}}$ and family $\mathbf{s} = (s_\lambda)_{\lambda \in \Theta}$ with $s_\lambda \in \mathbb{N} \cup \{\infty\}$.
\end{theorem}

\begin{proof}
We first verify that $I_{\Theta,\mathbf{s}}$ is a representation ideal. The projective ideal $I_{\operatorname{proj}}$ is closed under tensor products and duality. For any non-projective generator $M_t(l,r,\lambda c_l) \in I_{\Theta,\mathbf{s}}$, Lemma~\ref{lem:duality_isomorphisms} yields $M_t(l,r,\lambda c_l)^* \cong M_t(n-l,1-r,\lambda c_{n-l})$, so duality preserves both the normalized parameter $\lambda$ and the band index $t$.

Now consider the tensor product of $M_t(l,r,\lambda c_l) \in I_{\Theta,\mathbf{s}}$ with an arbitrary indecomposable module. Tensoring with a projective module always produces a projective module, which lies in $I_{\operatorname{proj}} \subseteq I_{\Theta,\mathbf{s}}$. By Lemma~\ref{lem:special-decomposition}, tensoring with $\Omega^a V(u,v)$ yields only projective summands and band modules of band index $t$ and normalized parameter $\lambda$, all of which belong to $I_{\Theta,\mathbf{s}}$. Similarly, tensoring with a band module $M_m(l',r',\mu c_{l'})$ yields only projective summands unless $\lambda = \mu$; when $\lambda = \mu$, every non-projective summand is a band module with normalized parameter $\lambda$ and band index $\min\{t,m\} \le t \le s_\lambda$, and hence lies in $I_{\Theta,\mathbf{s}}$. Therefore, $I_{\Theta,\mathbf{s}}$ is a representation ideal.

Conversely, let $I$ be any representation ideal of $r(H)$. Since $I_{\operatorname{proj}} \subseteq I \subseteq I_{\operatorname{max}}$, Lemma~\ref{lem:special ideals} implies that $I$ contains all projective classes and that every non-projective indecomposable class in $I$ is a band class. Suppose $M_s(l,r,\lambda c_l) \in I$. For any $a \in \mathbb{Z}_n$, equation~\eqref{eq:string_band} gives
\[
  V(1,a) \otimes M_s(l,r,\lambda c_l) \cong M_s(l,r+a,\lambda c_l) \oplus (\operatorname{proj}),
\]
so $M_s(l, r+a, \lambda c_l) \in I$. Tensoring with $V(2,0)$ yields
\[
  V(2,0) \otimes M_s(l,r,\lambda c_l)
  \cong M_s(l+1,r,\lambda c_{l+1}) \oplus M_s(l-1,r+1,\lambda c_{l-1}) \oplus (\operatorname{proj})
\]
for $1 \leq l \leq n-1$, with the convention $M_s(0,r,\lambda c_0) = M_s(n,r,\lambda c_n) = 0$. Since $I$ is a representation ideal, these non-projective summands lie in $I$. By induction, $M_s(l',r',\lambda c_{l'}) \in I$ for all $1 \leq l' \leq n-1$ and $r' \in \mathbb{Z}_n$. Furthermore, for any $1 \leq t \leq s$, equation~\eqref{eq:band_band} gives
\[
  M_t(1, 0, \lambda c_1) \otimes M_s(l, r, \lambda c_l) \cong M_t(l, r, \lambda c_l) \oplus M_t(n-l, r+l, \lambda c_{n-l}) \oplus (\operatorname{proj}),
\]
so $M_t(l, r, \lambda c_l) \in I$, and applying the same argument yields $M_t(l', r', \lambda c_{l'}) \in I$ for all $1 \leq l' \leq n-1$ and $r' \in \mathbb{Z}_n$.

Define
\[
  \Theta := \{\lambda \in \overline{\mathbf{k}} \mid M_t(l,r,\lambda c_l) \in I \text{ for some } t \geq 1,\; 1 \leq l < n,\; r \in \mathbb{Z}_n\},
\]
and for each $\lambda \in \Theta$, let $s_\lambda \in \mathbb{N} \cup \{\infty\}$ be the supremum of all integers $t \geq 1$ such that $M_t(l,r,\lambda c_l) \in I$. By construction, the pair $(\Theta, \mathbf{s})$ with $\mathbf{s} = (s_\lambda)_{\lambda \in \Theta}$ is uniquely determined by $I$, and
\[
  I = I_{\Theta,\mathbf{s}} = I_{\operatorname{proj}} \oplus \sum_{\lambda \in \Theta} \mathbb{Z}\{M_t(l, r, \lambda c_l) \mid 1 \leq l < n, \, r \in \mathbb{Z}_n, \, 1 \leq t \leq s_\lambda\}.
\]
In particular, $\Theta = \emptyset$ recovers $I_{\operatorname{proj}}$, while $\Theta = \overline{\mathbf{k}}$ with $s_\lambda = \infty$ for all $\lambda \in \overline{\mathbf{k}}$ recovers $I_{\operatorname{max}}$.
\end{proof}

\section{Restriction of $D(H_n(q))$-modules to $H_n(q)$-modules}\label{3}
Recall that for any finite-dimensional Hopf algebra $A$, a $\mathbf{k}$-space $M$ is a left module over the Drinfeld double $D(A)$ if and only if it is equipped with a compatible left $A$-module and left $A^*$-module structure satisfying 
$$a \cdot (f \cdot m) = \sum (a_1 \rightarrow f_2) \cdot ((a_2 \leftarrow f_1) \cdot m)$$
for all $a \in A$, $f \in A^*$, and $m \in M$, where we adopt Sweedler's notation for the coproducts $\Delta(a) = \sum a_1 \otimes a_2$ and $\Delta(f) = \sum f_1 \otimes f_2$. Here, $\rightarrow$ and $\leftarrow$ denote the left and right adjoint actions of $A$ on $A^*$, given respectively by
$$a \rightarrow f = \sum a_1 \rightharpoonup f \leftharpoonup S^{-1}a_2 \quad \text{and} \quad f \leftarrow a = \sum S^{-1}a_1 \rightharpoonup f \leftharpoonup a_2,$$
where $S^{-1}$ is the compositional inverse of the antipode $S$ of $A$. This is the compatibility condition arising from the multiplication in $D(A)$, see \cite[Definition~10.3.5]{Hopf-action}.

Returning to the Drinfeld double $H = D(H_n(q))$, we see from \cite{Chen-algebra} that the elements $a$ and $b$ of $H$ generate a Hopf subalgebra isomorphic to the Taft algebra $H_n(q)$. For convenience, we identify $H_n(q)$ with this Hopf subalgebra of $H$. The corresponding restriction functor 
$$
\operatorname{Res}^{H}_{H_n(q)} \colon H\text{-mod} \longrightarrow H_n(q)\text{-mod}
$$
preserves finite direct sums, tensor products, and the trivial module. It therefore induces a unital ring homomorphism $\rho \colon r(H) \rightarrow r(H_n(q))$ given by $\rho(X) = \operatorname{Res}^{H}_{H_n(q)} X$. The restrictions of the indecomposable $H$-modules will be determined below.

\begin{lemma}\label{lem:simple modules}
Let $V(l,r)$ be a simple left $H$-module. Then we have
\[
\operatorname{Res}^{H}_{H_n(q)} V(l,r) \cong M(l,-r).
\]
\end{lemma}

\begin{proof}
Let $\{v_1, \dots, v_l\}$ be the standard $\mathbf{k}$-basis of $V(l, r)$ and $\{w_1, \dots, w_l\}$ be that of $M(l, -r)$. The linear bijection $\phi(v_j) = w_j$ preserves the action of $h$. For the generator $g$, we have
\[
\phi(g \cdot v_j) = q^{r+j-1} w_j = q^{-(-r)+j-1} w_j = g \cdot \phi(v_j),
\]
which proves that $\phi$ is an isomorphism of $H_n(q)$-modules.
\end{proof}

\begin{lemma}\label{lem:band modules}
Let $M_s(l, r, \eta)$ be the band module for $1 \le l < n$, $r \in \mathbb{Z}_n$, $s \ge 1$, and $\eta \in \overline{\mathbf{k}} = \mathbf{k} \cup \{\infty\}$. Then we have the following isomorphism of left $H_n(q)$-modules
\begin{equation*}
    \operatorname{Res}_{H_n(q)}^H M_s(l, r, \eta) \cong
    \begin{cases}
        sM(n, -r-l), & \text{if } \eta \in \mathbf{k}, \\[6pt]
        \begin{aligned}
            &(s-1)M(n, -r-l) \\
            &{}\oplus M(n-l, -r-l) \oplus M(l, -r)
        \end{aligned}, & \text{if } \eta = \infty.
    \end{cases}
\end{equation*}
\end{lemma}

\begin{proof}
Let $\{v_{i, j} \mid 1 \le i \le n, \; 1 \le j \le s\}$ be the standard basis of $M_s(l, r, \eta)$. For $\eta = \infty$, we define the subspaces
\[
    U_j = \text{span}\{v_{1,j}, \dots, v_{n-l,j}, \; v_{n-l+1,j-1}, \dots, v_{n,j-1}\}, 1 \le j \le s+1,
\]
where we adopt the convention that $v_{i,0} = v_{i,s+1} = \mathbf{0}$. By the module structure described in Section 2, it is easy to check that each $U_j$ is an $H_n(q)$-submodule, with isomorphisms $U_1 \cong M(n-l, -r-l)$, $U_{s+1} \cong M(l, -r)$, and $U_j \cong M(n, -r-l)$ for $2 \le j \le s$. Consequently, we obtain the direct sum decomposition
\[
    \begin{aligned}
        &\quad \operatorname{Res}_{H_n(q)}^H M_s(l, r, \eta) = \bigoplus_{j=1}^{s+1} U_j \\
        &\cong M(n-l, -r-l) \oplus M(l, -r) \oplus (s-1)M(n, -r-l).
    \end{aligned}
\]
Similarly, for $\eta \in \mathbf{k}$, each subspace $W_j = \text{span}\{v_{1,j}, \dots, v_{n,j}\}$ ($1 \le j \le s$) is an $H_n(q)$-submodule isomorphic to $M(n, -r-l)$. Hence, we have
\[
    \operatorname{Res}_{H_n(q)}^H M_s(l, r, \eta) = \bigoplus_{j=1}^s W_j \cong s M(n, -r-l),
\]
\end{proof}

\begin{lemma}\label{lem:indecomposable projective modules}
Let $P(l,r)$ be an indecomposable projective $H$-module, where $1 \le l < n$ and $r \in \mathbb{Z}_n$. Then, as left $H_n(q)$-modules, we have 
\[
\operatorname{Res}^{H}_{H_n(q)} P(l,r) \cong M(n,-r) \oplus M(n,-r-l).
\]
\end{lemma}

\begin{proof}
By the structure of $P(l,r)$, we have
\[
\begin{aligned}
\dim_{\mathbf{k}} P(l,r) &= \dim_{\mathbf{k}} \mathrm{rad}^2 P(l,r) + \dim_{\mathbf{k}} \bigl( P(l,r)/\mathrm{rad} P(l,r) \bigr) \\
&\quad + \dim_{\mathbf{k}} \bigl( \mathrm{rad} P(l,r)/\mathrm{rad}^2 P(l,r) \bigr) \\
&= \dim_{\mathbf{k}} V(l,r) + \dim_{\mathbf{k}} V(l,r) + 2\dim_{\mathbf{k}} V(n-l, r+l) \\
&= l + l + 2(n-l) = 2n.
\end{aligned}
\]
By the Nichols--Zoeller theorem \cite{Hopf-Freeness}, $\operatorname{Res}^{H}_{H_n(q)} P(l,r)$ is a projective $H_n(q)$-module. Since $\dim_{\mathbf{k}} P(l,r) = 2n$ and every indecomposable projective $H_n(q)$-module has dimension $n$, $\operatorname{Res}^{H}_{H_n(q)} P(l,r)$ is the direct sum of two such modules.

Recall from \cite{Chen-decomposition} that $P(l, r)$ is the projective cover of $V(l, r)$ over $H$. By the $H$-module surjection $P(l,r) \rightarrow V(l,r)$ and Lemma \ref{lem:simple modules}, we obtain an $H_n(q)$-module surjection
\[
 \operatorname{Res}^{H}_{H_n(q)} P(l,r) \rightarrow M(l,-r).
\]
Since $\operatorname{Res}^{H}_{H_n(q)} P(l,r)$ is projective, the existence of this surjection suggests that the projective cover of $M(l,-r)$, namely $M(n,-r)$, splits off as a direct summand of $\operatorname{Res}^{H}_{H_n(q)} P(l,r)$.

Dually, it is known that $\operatorname{soc}(P(l,r)) \cong V(l,r)$ as $H$-modules. Restricting to $H_n(q)$ and applying Lemma \ref{lem:simple modules} yields an injection $\iota \colon M(l,-r) \rightarrow \operatorname{Res}^{H}_{H_n(q)} P(l,r)$. Since $H_n(q)$ is self-injective, the projective module $\operatorname{Res}^{H}_{H_n(q)} P(l,r)$ is also injective. Let $E(-)$ denote the injective envelope of an $H_n(q)$-module. We have $E(M(l,-r)) \cong E(\operatorname{soc}(M(l,-r))) \cong M(n,-r-l)$. Therefore, $M(n,-r-l)$ is a direct summand of $\operatorname{Res}^{H}_{H_n(q)} P(l,r)$.

Since $1 \le l < n$, $M(n,-r)$ and $M(n,-r-l)$ are non-isomorphic. We conclude that
\[
\operatorname{Res}^{H}_{H_n(q)} P(l,r) \cong M(n,-r) \oplus M(n,-r-l).
\]
\end{proof}

\begin{lemma}\label{lem:homomorphism_criterion}
Let $M(l_1, i_1)$ and $M(l_2, i_2)$ be two indecomposable $H_n(q)$-modules, where $1 \leq l_1, l_2 \leq n$ and $i_1, i_2 \in \mathbb{Z}_n$. Suppose that $\kappa \in \{1, \dots, n\}$ is the unique integer such that $\kappa \equiv i_2 - i_1 + 1 \pmod n$, we have
$$
\dim_{\mathbf{k}} \operatorname{Hom}_{H_n(q)}(M(l_1, i_1), M(l_2, i_2)) = 
\begin{cases} 
1, & \text{if } l_2 - l_1 < \kappa \leq l_2, \\
0, & \text{otherwise.}
\end{cases}
$$
\end{lemma}

\begin{proof}
Let $\{v_1,\ldots,v_{l_1}\}$ and $\{w_1,\ldots,w_{l_2}\}$ be the standard bases of $M(l_1,i_1)$ and $M(l_2,i_2)$, respectively. The actions of the generators on $M(l_1, i_1)$ are given by $g\cdot v_j=q^{-i_1+j-1}v_j$ and $h\cdot v_j=v_{j+1}$ (with the convention $v_{l_1+1}=0$). The actions on $M(l_2,i_2)$ are defined similarly, under the convention that $w_t=0$ for all $t>l_2$.

Let $f\in\operatorname{Hom}_{H_n(q)}\bigl(M(l_1,i_1),M(l_2,i_2)\bigr)$ be a non-zero homomorphism. Since $v_j=h^{j-1}\cdot v_1$, the homomorphism $f$ is completely determined by $f(v_1)$. Hence $f(v_1) \neq 0$. Since $g\cdot f(v_1)=f(g\cdot v_1)=q^{-i_1}f(v_1)$, $f(v_1)$ is an eigenvector of $g$ with eigenvalue $q^{-i_1}$. The eigenvalues $q^{-i_2},q^{-i_2+1},\ldots,q^{-i_2+l_2-1}$ of $g$ on $M(l_2,i_2)$ are distinct because $q$ is a primitive $n$-th root of unity and $l_2 \leq n$. Consequently, we have $f(v_1) = c w_k$ for $1 \le k \le l_2$, $c \neq 0$ and $q^{-i_2+k-1}=q^{-i_1}$, which implies $k\equiv i_2-i_1+1\pmod n$ and the homomorphism space is one-dimensional. By the definition of $\kappa$ and the bounds $1\leq k\leq l_2\leq n$, we deduce $k=\kappa$ and $\kappa\leq l_2$. We have $0=f(h^{l_1}\cdot v_1)=h^{l_1}\cdot f(v_1)=c(h^{l_1}\cdot w_\kappa)$. Since $c\neq 0$, we obtain $h^{l_1}\cdot w_\kappa=0$, and hence $\kappa>l_2-l_1$. 

Conversely, suppose $l_2-l_1<\kappa\leq l_2$. Define a linear map $\varphi: M(l_1,i_1) \to M(l_2,i_2)$ by setting 
\[
\varphi(v_j)=w_{\kappa+j-1}, \qquad 1\leq j\leq l_1.
\]

By the condition $\kappa \equiv i_2 - i_1 + 1 \pmod n$, the map $\varphi$ preserves the action of $g$. The relation $\varphi(h \cdot v_j) = h \cdot \varphi(v_j)$ follows immediately from the definition of $\varphi$ for all $1 \leq j < l_1$. For $j = l_1$, the inequality $\kappa+l_1>l_2$ yields $h \cdot \varphi(v_{l_1}) = h \cdot w_{\kappa+l_1-1} = 0 = \varphi(h \cdot v_{l_1})$. It follows that $\varphi$ is a non-zero $H_n(q)$-module homomorphism.
\end{proof}

\begin{lemma}\label{lem:specific_vanishing_and_sequence}
For $1 \le l < n$ and $i \in \mathbb{Z}_n$, the following statements hold:
\begin{enumerate}
    \item[(1)] $\operatorname{Hom}_{H_n(q)}(M, N) = 0$, whenever $(M, N)$ is one of the following pairs
    \[
    (M(l, i), M(n, i)), \quad (M(n, i-l), M(l, i)), \quad \text{or} \quad (M(n, i), M(n-l, i-l)).
    \]
    \item[(2)] For any non-zero homomorphism $f: M(n,i) \to M(l,i)$, $f$ is surjective and we have $\ker f \cong M(n-l, i-l)$.
    \item[(3)] For any non-zero homomorphism $f: M(l,i) \to M(n, i-l)$, $f$ is injective and we have $\coker f \cong M(n-l, i-l)$.
\end{enumerate}
\end{lemma}

\begin{proof}
(1) The results follow immediately from Lemma \ref{lem:homomorphism_criterion}.

(2) Let $\{v_1,\ldots,v_n\}$, $\{w_1,\ldots,w_l\}$, and $\{u_1,\ldots,u_{n-l}\}$ be the standard bases of $M(n,i)$, $M(l,i)$, and $M(n-l,i-l)$, respectively. Applying Lemma~\ref{lem:homomorphism_criterion} with $(l_1,i_1)=(n,i)$ and $(l_2,i_2)=(l,i)$, we have
\[
\dim_{\mathbf{k}}\operatorname{Hom}_{H_n(q)}\bigl(M(n,i),M(l,i)\bigr)=1.
\]
Let $f \in \operatorname{Hom}_{H_n(q)}\bigl(M(n,i),M(l,i)\bigr)$ be a non-zero homomorphism and define the $\mathbf{k}$-linear map $\pi_0:M(n,i)\to M(l,i)$ by $\pi_0(v_j)=w_j$ for $1\leq j\leq l$ and $0$ otherwise. It is easy to check that this map is a surjective $H_n(q)$-homomorphism. Since $\dim_{\mathbf{k}}\operatorname{Hom}_{H_n(q)}\bigl(M(n,i),M(l,i)\bigr)=1$, $f$ must be of the form $f=c\pi_0$ for some $c\in \mathbf{k}^*$, which implies that $f$ is surjective and $\ker f=\ker\pi_0$. By the definition of $\pi_0$, we have $\ker \pi_0=\operatorname{span}_{\mathbf{k}}\{v_{l+1},\ldots,v_n\}$. From this basis, it is clear that $\ker f \cong M(n-l, i-l)$ under the mapping $v_{l+j} \mapsto u_j$.

(3) Similarly to (2), Lemma \ref{lem:homomorphism_criterion} yields
\[
\dim_{\mathbf{k}}\operatorname{Hom}_{H_n(q)}(M(l,i), M(n,i-l)) = 1.
\]
Let $\{v_1, \dots, v_l\}$ and $\{w_1, \dots, w_n\}$ be the standard bases of $M(l,i)$ and $M(n,i-l)$, respectively. This Hom-space is spanned by the injective $H_n(q)$-homomorphism $\iota_0$ defined by $\iota_0(v_j) = w_{n-l+j}$ for $1 \leq j \leq l$. Thus, any non-zero homomorphism $f = c\iota_0$ is injective. Since $\operatorname{im} f = \operatorname{span}_{\mathbf{k}}\{w_{n-l+1}, \dots, w_n\}$, it immediately follows that $\coker f \cong M(n-l, i-l)$.
\end{proof}

\begin{lemma}\label{lem:kernels-and-cokernels}
Suppose $1 \leq l < n$, $r \in \mathbb{Z}_n$ and $s \geq 1$. Then the following hold:
\begin{enumerate}
    \item[(1)] For every epimorphism $f\colon M(n,-r)\oplus sM(n,-r-l)\longrightarrow M(l,-r)$, we have
    \[
    \ker f \cong M(n-l,-r-l)\oplus sM(n,-r-l).
    \]

    \item[(2)] For every monomorphism $g\colon M(l,-r)\longrightarrow sM(n,-r)\oplus M(n,-r-l)$, we have
    \[
    \coker g \cong sM(n,-r)\oplus M(n-l,-r-l).
    \]
\end{enumerate}
\end{lemma}

\begin{proof}
By Lemma \ref{lem:specific_vanishing_and_sequence}, we have $\operatorname{Hom}_{H_n(q)}(M(n,-r-l), M(l,-r))= 0$. Consequently, any epimorphism $f$ in (1) is of the form $f = (f_0, 0)$ for some epimorphism $f_0 : M(n,-r) \twoheadrightarrow M(l,-r)$. Applying Lemma \ref{lem:specific_vanishing_and_sequence} again, we obtain
\begin{align*}
\ker f &= \ker f_0 \oplus sM(n,-r-l) \\
&\cong M(n-l,-r-l) \oplus sM(n,-r-l).
\end{align*}

Similarly, it follows from Lemma \ref{lem:specific_vanishing_and_sequence} that $\operatorname{Hom}_{H_n(q)}(M(l,-r), M(n,-r)) = 0$. Any monomorphism $g$ in (2) is of the form $g = (0, g_0)$ for some monomorphism $g_0 : M(l,-r) \hookrightarrow M(n,-r-l)$. Therefore, we have
\begin{align*}
\operatorname{coker} g &= sM(n,-r) \oplus \operatorname{coker} g_0 \\
&\cong sM(n,-r) \oplus M(n-l,-r-l).
\end{align*}
\end{proof}

\begin{lemma}\label{lem:cancellation}
Let $A$ be a finite-dimensional algebra, and let $M$, $N$, $P$, and $Q$ be finite-dimensional left $A$-modules, where $P$ is projective and $Q$ is injective. Then the following statements hold:
\begin{enumerate}
    \item[\textup{(1)}] For any epimorphism $F: M \oplus P \twoheadrightarrow N \oplus P$, there exists an epimorphism $F': M \twoheadrightarrow N$ such that $\ker F' \cong \ker F$.
    \item[\textup{(2)}] For any monomorphism $G: M \oplus Q \hookrightarrow N \oplus Q$, there exists a monomorphism $G': M \hookrightarrow N$ such that $\coker G' \cong \coker G$.
\end{enumerate}
\end{lemma}

\begin{proof}
The results follow immediately from \cite[Lemma 4.1]{{Andruskiewitsch-Bagio-Flora-Flores}}.
\end{proof}

\begin{proposition}\label{pro:string modules}
Let $1 \leq l < n$, $r \in \mathbb{Z}_n$ and $s \geq 0$. As $H_n(q)$-modules, we have
\begin{alignat*}{2}
(1) \quad &\operatorname{Res}^{H}_{H_n(q)} \Omega^s V(l,r) &&\cong 
\begin{cases} 
M(l, -r) \oplus s M(n, -r), & \text{if } s \text{ is even}, \\
M(n-l, -r-l) \oplus s M(n, -r-l), & \text{if } s \text{ is odd},
\end{cases} \\[1ex]
(2) \quad &\operatorname{Res}^{H}_{H_n(q)} \Omega^{-s} V(l,r) &&\cong 
\begin{cases} 
M(l, -r) \oplus s M(n, -r-l), & \text{if } s \text{ is even}, \\
M(n-l, -r-l) \oplus s M(n, -r), & \text{if } s \text{ is odd}.
\end{cases}
\end{alignat*}
\end{proposition}

\begin{proof}
We prove (1) by induction on $s$, omitting the similar proof of (2). For $s \ge 1$, we set
\[
P_{s-1} = 
\begin{cases} 
s P(l, r), & \text{if } s \text{ is odd}, \\
s P(n-l, r+l), & \text{if } s \text{ is even}.
\end{cases}
\]
From the minimal projective resolution of $V(l, r)$ over $H$, we obtain the short exact sequences of left $H$-modules
\[
0 \rightarrow \Omega^{s} V(l, r) \rightarrow P_{s-1} \rightarrow \Omega^{s-1} V(l, r) \rightarrow 0.
\]
For $s = 1$, restricting to $H_n(q)$ and applying Lemmas \ref{lem:simple modules} and \ref{lem:indecomposable projective modules}, we have the following short exact sequence of $H_n(q)$-modules
\[
0 \rightarrow \operatorname{Res}^{H}_{H_n(q)} \Omega V(l, r) \rightarrow M(n,-r) \oplus M(n,-r-l) \rightarrow M(l,-r) \rightarrow 0.
\]
It then follows from Lemma \ref{lem:kernels-and-cokernels} that
\[
\operatorname{Res}^{H}_{H_n(q)} \Omega V(l, r) \cong M(n-l,-r-l) \oplus M(n,-r-l).
\]
For even $s$, assume by the inductive hypothesis that
\[
\operatorname{Res}^{H}_{H_n(q)} \Omega^{s-1} V(l,r) \cong M(n-l, -r-l) \oplus (s-1) M(n, -r-l).
\]
Then, restricting the short exact sequence 
$$0 \rightarrow \Omega^{s} V(l, r) \rightarrow P_{s-1} \rightarrow \Omega^{s-1} V(l, r) \rightarrow 0$$
to $H_n(q)$ yields the short exact sequence of $H_n(q)$-modules
\[
0 \rightarrow \operatorname{Res}^{H}_{H_n(q)} \Omega^{s} V(l, r) \rightarrow sM(n,-r) \oplus sM(n,-r-l) \rightarrow \operatorname{Res}^{H}_{H_n(q)} \Omega^{s-1} V(l,r) \rightarrow 0.
\]
Applying Lemma \ref{lem:kernels-and-cokernels} and Lemma \ref{lem:cancellation}, we conclude that
\[
\operatorname{Res}^{H}_{H_n(q)} \Omega^s V(l,r) \cong M(l, -r) \oplus s M(n, -r).
\]
For odd $s > 1$, an analogous argument shows that
\[
\operatorname{Res}^{H}_{H_n(q)} \Omega^s V(l,r) \cong M(n-l, -r-l) \oplus s M(n, -r-l).
\]
\end{proof}

\section{The gamma invariant of the Drinfeld double $D(H_n(q))$}\label{4}
As shown in \cite{gamma invariants}, the Taft algebra $H_n(q)$ has a unique representation ideal, since its projective and maximal ideals coincide. We denote this ideal by $I_{\operatorname{max}}^{\circ}$ and its gamma invariant by $\gamma_{\operatorname{max}}^{\circ}$ to distinguish them from those of $D(H_n(q))$. According to \cite{gamma invariants}, for any $x \in r(H_n(q))_{\geq 0}$, the value $\gamma_{\operatorname{max}}^{\circ}(x)$ equals the Frobenius--Perron dimension of the image $\bar{x}$ in the quotient ring $r(H_n(q))/I_{\operatorname{max}}^{\circ}$. In particular, for the standard basis elements $M(l,r)$ with $1 \le l \le n$ and $r \in \mathbb{Z}_n$,
\begin{equation}\label{eq:gamma-Taft-basis}
  \gamma_{\operatorname{max}}^{\circ}(M(l,r)) = \frac{\sin\left(\frac{l\pi}{n}\right)}{\sin\left(\frac{\pi}{n}\right)}.
\end{equation}
By $\mathbb{Z}$-linear extension, $\gamma_{\operatorname{max}}^{\circ}$ therefore induces a ring homomorphism.

\begin{lemma}\label{lem:gamma invariant on Taft algebra}
For any $1 \le l < n$, $r \in \mathbb{Z}_n$, and $s \in \mathbb{Z}$, we have
\[
  \gamma_{\operatorname{max}}^{\circ}\bigl(\operatorname{Res}^{H}_{H_n(q)} \Omega^s V(l,r)\bigr) = \frac{\sin\left(\frac{l\pi}{n}\right)}{\sin\left(\frac{\pi}{n}\right)}.
\]
\end{lemma}

\begin{proof}
For $s = 0$, Lemma~\ref{lem:simple modules} and \eqref{eq:gamma-Taft-basis} yield
\[
  \gamma_{\operatorname{max}}^{\circ}\bigl(\operatorname{Res}^{H}_{H_n(q)} V(l,r)\bigr) = \gamma_{\operatorname{max}}^{\circ}(M(l,-r)) = \frac{\sin\left(\frac{l\pi}{n}\right)}{\sin\left(\frac{\pi}{n}\right)}.
\]
For $s \ne 0$, the same formula follows from Proposition~\ref{pro:string modules} and \eqref{eq:gamma-Taft-basis} by the linearity of $\gamma_{\operatorname{max}}^{\circ}$.
\end{proof}

\begin{lemma}\label{lem:res-Ms}
For $1 \leq l < n$, $r \in \mathbb{Z}_n$, $s \geq 1$, and $\eta \in \overline{\mathbf{k}}$, we have
\[
  \gamma_{\operatorname{max}}^{\circ}\bigl(\operatorname{Res}_{H_n(q)}^{H} M_s(l, r, \eta)\bigr) =
  \begin{cases}
    0, & \text{if } \eta \in \mathbf{k}, \\[6pt]
    2\,\dfrac{\sin\left(\frac{l\pi}{n}\right)}{\sin\left(\frac{\pi}{n}\right)}, & \text{if } \eta = \infty.
  \end{cases}
\]
\end{lemma}

\begin{proof}
By the linearity of $\gamma_{\operatorname{max}}^{\circ}$, the assertion follows immediately from Lemma~\ref{lem:band modules} and \eqref{eq:gamma-Taft-basis}.
\end{proof}

We next compute the gamma values of the standard basis elements of the Green ring $r(H)$ relative to an arbitrary representation ideal $I_{\Theta,\mathbf{s}} = I_{\mathfrak{x}}$.

\begin{proposition}\label{pro:gamma invariant on D(H)}
For $1 \le l < n$, $r \in \mathbb{Z}_n$, and $s \in \mathbb{Z}$, the gamma growth relative to the representation ideal $I_{\Theta,\mathbf{s}}$ satisfies
\[
  \gamma_{\mathfrak{x}}(\Omega^s V(l,r)) = \frac{\sin\left(\frac{l\pi}{n}\right)}{\sin\left(\frac{\pi}{n}\right)}.
\]
\end{proposition}

\begin{proof}
Let $(\operatorname{proj})$ denote the projective direct summand of the corresponding module. For the indecomposable $H_n(q)$-modules $M(l, r)$, combining \eqref{eq:1.1} and \eqref{eq:1.2} and setting $j = l_1 - i$ yields
\begin{equation}\label{eq:4.2}
\begin{aligned}
  M(l, r) \otimes M(l', r')
  &\cong \bigoplus_{i=1}^{\min\{l_1, n-l_2\}} M(l_2-l_1-1+2i, r+r'+i-l_1) \oplus (\operatorname{proj}) \\
  &\cong \bigoplus_{j=\max\{0, l_1+l_2-n\}}^{l_1-1} M(l_1+l_2-1-2j, r+r'-j) \oplus (\operatorname{proj}),
\end{aligned}
\end{equation}
where $l_1 = \min\{l, l'\}$ and $l_2 = \max\{l, l'\}$. An indecomposable module $M(l,r)$ over $H_n(q)$ (resp.\ $V(l,r)$ over $H$) lies in the corresponding projective ideal if and only if $l = n$. For $1 \leq i \leq \min\{l_1, n-l_2\}$, the first index of each summand in the direct sums of \eqref{eq:4.2} and \eqref{eq:string_string} satisfies
\[
  1 \leq l_2 - l_1 - 1 + 2i = (l_2 + i) + (i - l_1) - 1 \leq n - 1.
\]
Hence none of these summands is projective, and their classes lie outside the respective representation ideals. Although the corresponding non-projective summands in \eqref{eq:4.2} and \eqref{eq:string_string} may differ in their second indices, they have the exact same first indices and multiplicities. Iterating this comparison shows that the non-projective tensor powers of $M(l,r)$ and $V(l,r)$ match in first indices and multiplicities. Since $\dim_{\mathbf{k}} M(l,r) = \dim_{\mathbf{k}} V(l,r) = l$, the associated core-dimension sequences coincide, and consequently
\[
  \gamma_{\mathfrak{x}}(V(l,r)) = \gamma_{\operatorname{max}}^{\circ}(M(l,r)) = \frac{\sin\left(\frac{l\pi}{n}\right)}{\sin\left(\frac{\pi}{n}\right)}.
\]

For $s \in \mathbb{Z}^*$, it follows from the Loewy-layer structure of string modules over $H$ \cite{Chen-decomposition} that
\[
  \dim_{\mathbf{k}} \Omega^{s}V(l,r) =
  \begin{cases}
    (|s|+1)l + |s|(n-l) = |s|n + l, & \text{if } s \text{ is even}, \\[2mm]
    |s|l + (|s|+1)(n-l) = (|s|+1)n - l, & \text{if } s \text{ is odd}.
  \end{cases}
\]
In particular,
\[
  l \le \dim_{\mathbf{k}} \Omega^s V(l, r) \le \bigl((|s|+1)n + 1\bigr)l.
\]
By Theorem~\ref{thm:representation-ideals}, $\Omega^s V(l,r) \notin I_{\Theta,\mathbf{s}}$. Combining the dimension bounds above with \eqref{eq:string_string} gives
\[
  c_t^{\mathfrak{x}}(V(l, r)) \le c_t^{\mathfrak{x}}(\Omega^s V(l, r)) \le \bigl((t|s|+1)n + 1\bigr) c_t^{\mathfrak{x}}(V(l, r)).
\]
Taking $t$-th roots and letting $t \to \infty$, we obtain $\gamma_{\mathfrak{x}}(\Omega^s V(l,r)) = \gamma_{\mathfrak{x}}(V(l,r))$ for all $s \in \mathbb{Z}^*$. Thus, for all $s \in \mathbb{Z}$,
\[
  \gamma_{\mathfrak{x}}(\Omega^s V(l,r)) = \frac{\sin\left(\frac{l\pi}{n}\right)}{\sin\left(\frac{\pi}{n}\right)}.
\]
\end{proof}

For convenience, set $d_l := \frac{\sin\left(\frac{l\pi}{n}\right)}{\sin\left(\frac{\pi}{n}\right)}$. We record the following trigonometric identities.

\begin{lemma}\label{lem:identities}
For $1 \leq l, l' < n$, let $l_1 = \min\{l, l'\}$ and $l_2 = \max\{l, l'\}$. Then
\begin{align}
    \sum_{i=\max\{0, l_1+l_2-n\}}^{l_1-1} d_{l_1+l_2-1-2i} &= d_{l_1} d_{l_2}, \label{eq:s1} \\[1ex]
    \sum_{i=l_2}^{\min\{l_1+l_2, n\}-1} d_{n+l_1+l_2-1-2i} &= d_{l_1} d_{l_2}. \label{eq:s2}
\end{align}
\end{lemma}

\begin{proof}
Let $\theta = \pi/n$. We first prove \eqref{eq:s1}. If $l_1 + l_2 \leq n$, consider the identity
\[
  2\sin\bigl((l_1+l_2-1-2j)\theta\bigr)\sin\theta = \cos\bigl((l_1+l_2-2-2j)\theta\bigr) - \cos\bigl((l_1+l_2-2j)\theta\bigr).
\]
Summing from $j = 0$ to $l_1 - 1$ and dividing by $2\sin^2\theta$ yields \eqref{eq:s1}. Next, note that $d_l = d_{n-l}$. If $l_1 + l_2 > n$, set $l_1' = n - l_1$ and $l_2' = n - l_2$; then $l_2' \le l_1'$ and $l_1' + l_2' < n$, so the first case implies
\[
  \sum_{i=l_1+l_2-n}^{l_1-1} d_{l_1+l_2-1-2i} = \sum_{j=0}^{l_2'-1} d_{l_1'+l_2'-1-2j} = d_{l_1'} d_{l_2'} = d_{l_1} d_{l_2}.
\]
Finally, substituting $l_1 + l_2 - 1 - i$ for $i$ in \eqref{eq:s1} gives \eqref{eq:s2}.
\end{proof}

\begin{proposition}\label{pro:gamma-band-outside}
For $1 \leq l < n$, $r \in \mathbb{Z}_n$, $s \geq 1$, and $\eta \in \overline{\mathbf{k}}$, let $M_s(l, r, \eta)$ be a band module outside $I_{\Theta,\mathbf{s}}$. Then
\[
  \gamma_{\mathfrak{x}}(M_s(l, r, \eta)) = 2\frac{\sin\left(\frac{l\pi}{n}\right)}{\sin\left(\frac{\pi}{n}\right)}.
\]
\end{proposition}

\begin{proof}
Let $M = M_s(l, r, \eta)$ and set $C_t = \operatorname{core}_{\mathfrak{x}}(M^{\otimes t})$. By Lemma~\ref{lem:special-decomposition}, we have $C_{t+1} \cong \operatorname{core}_{\mathfrak{x}}(M \otimes C_t)$, and every indecomposable summand of $C_t$ is a band module with band index $s$ and normalized parameter $\lambda = \eta/c_l$, where $c_l = q^{1-l}(l)_q$. Thus we may write
\[
  C_t \cong \bigoplus_{j=1}^{n-1} \bigoplus_{\nu=1}^{a_{t,j}} M_s(j, r_{t,j,\nu}, \lambda c_j),
\]
where $a_{t,j} \ge 0$ is the number of band summands of $C_t$ with first index $j$. Let $\theta = \pi/n$ and define
\[
  W_t := \sum_{j=1}^{n-1} a_{t,j} \sin(j\theta).
\]
For any band summand $N = M_s(j, r', \lambda c_j)$ of $C_t$, Lemma~\ref{lem:decomposition} gives $\operatorname{core}_{\mathfrak{x}}(M \otimes N) \cong S_1^{\eta}(l,r;j,r') \oplus S_2^{\eta}(l,r;j,r')$. By Lemma~\ref{lem:identities}, summing $\sin(p\theta)$ over all first indices $p$ occurring in $S_1^{\eta}(l,r;j,r') \oplus S_2^{\eta}(l,r;j,r')$ yields $2\sin(j\theta) d_l$. Summing over all band summands of $C_t$, we obtain
\[
  W_{t+1} = \sum_{j=1}^{n-1} 2 a_{t,j} d_l \sin(j\theta) = 2d_l W_t.
\]
Since $C_1 \cong M$, we have $W_1 = \sin(l\theta)$, and hence $W_t = (2d_l)^{t-1} \sin(l\theta)$. Let $A_t = \sum_{j=1}^{n-1} a_{t,j}$ be the total number of indecomposable band summands of $C_t$. Using $\sin\theta \le \sin(j\theta) \le 1$ for $1 \le j \le n-1$, we obtain $W_t \le A_t \le W_t / \sin\theta$. Taking $t$-th roots and letting $t \to \infty$ gives $\lim_{t \to \infty} \sqrt[t]{A_t} = 2d_l$. Since each band summand of $C_t$ has dimension $sn$, we have $\dim_{\mathbf{k}} C_t = sn A_t$, and therefore
\[
  \gamma_{\mathfrak{x}}(M_s(l, r, \eta)) = \lim_{t \to \infty} \sqrt[t]{\dim_{\mathbf{k}} C_t} = \lim_{t \to \infty} \sqrt[t]{sn A_t} = 2d_l.
\]
\end{proof}

Next, we compute the gamma value of an arbitrary finite-dimensional $H$-module relative to $I_{\Theta,\mathbf{s}}$. Fix a representation ideal $I_{\Theta,\mathbf{s}}$ with basis $\{x_i\}_{i \in \mathfrak{x}}$, which uniquely determines $(\Theta, \mathbf{s})$ by Theorem~\ref{thm:representation-ideals}. For each $\lambda \in \Theta$, recall that $s_\lambda$ is the supremum of all band indices $t$ such that $M_t(l,r,\lambda c_l) \in I_{\Theta,\mathbf{s}}$ for $1 \leq l < n$ and $r \in \mathbb{Z}_n$. Define $s_{\mathfrak{x}} \colon \overline{\mathbf{k}} \to \mathbb{N} \cup \{0, \infty\}$ by
\[
  s_{\mathfrak{x}}(\lambda) =
  \begin{cases}
    0, & \lambda \notin \Theta, \\
    s_\lambda, & \lambda \in \Theta \text{ and } s_\lambda < \infty, \\
    \infty, & \lambda \in \Theta \text{ and } s_\lambda = \infty,
  \end{cases}
\]
and set $\Lambda_{\mathfrak{x}} := \{\lambda \in \overline{\mathbf{k}} \mid s_{\mathfrak{x}}(\lambda) < \infty\}$.

\begin{lemma}\label{lem:defining property}
Let $1 \leq l < n$ and $r \in \mathbb{Z}_n$. Then the following statements hold:
\begin{enumerate}
    \item[(1)] For $\lambda \in \overline{\mathbf{k}}$ and $t \geq 1$, we have $M_t(l, r, \lambda c_l) \notin I_{\Theta, \mathbf{s}}$ if and only if $t > s_{\mathfrak{x}}(\lambda)$.
    \item[(2)] The set $\Lambda_{\mathfrak{x}}$ consists precisely of those $\lambda \in \overline{\mathbf{k}}$ for which $M_t(l, r, \lambda c_l) \in I_{\Theta, \mathbf{s}}$ holds for only finitely many $t \geq 1$.
\end{enumerate}
\end{lemma}

\begin{proof}
(1) By definition of $I_{\Theta, \mathbf{s}}$, we have $M_t(l, r, \lambda c_l) \in I_{\Theta, \mathbf{s}}$ if and only if $\lambda \in \Theta$ and $t \leq s_\lambda$, which is equivalent to $t \leq s_{\mathfrak{x}}(\lambda)$.

(2) By (1), only finitely many band indices $t \geq 1$ satisfy $M_t(l, r, \lambda c_l) \in I_{\Theta, \mathbf{s}}$ if and only if $s_{\mathfrak{x}}(\lambda) < \infty$, i.e., $\lambda \in \Lambda_{\mathfrak{x}}$.
\end{proof}

Define a $\mathbb{Z}$-linear map $\chi_{\mathfrak{x}} \colon r(H) \to \mathbb{R}$ on the indecomposable basis by
\[
  \chi_{\mathfrak{x}}(Y) =
  \begin{cases}
    d_l, & \text{if } Y \cong \Omega^a V(l,r), \\
    2d_l, & \text{if } Y \cong M_t(l,r,\lambda c_l), \\
    0, & \text{if } Y \in I_{\Theta,\mathbf{s}},
  \end{cases}
\]
where $a \in \mathbb{Z}$, $1 \leq l < n$, $r \in \mathbb{Z}_n$, $\lambda \in \Lambda_{\mathfrak{x}}$, and $t > s_{\mathfrak{x}}(\lambda)$.

For a finite-dimensional $H$-module $M$, $1 \leq l < n$, and $\lambda \in \overline{\mathbf{k}}$, let $m_l(M)$ and $n_l(M, \lambda)$ denote the total multiplicities in $M$ of the indecomposable summands of the form $\Omega^a V(l,r)$ ($a \in \mathbb{Z}$, $r \in \mathbb{Z}_n$) and $M_t(l,r,\lambda c_l)$ ($r \in \mathbb{Z}_n$, $t > s_{\mathfrak{x}}(\lambda)$), respectively. Define
\[
  A(M) := \sum_{l=1}^{n-1} m_l(M) d_l \qquad \text{and} \qquad b_\lambda(M) := 2\sum_{l=1}^{n-1} n_l(M,\lambda) d_l.
\]

\begin{theorem}\label{thm:gamma value}
Let $I_{\Theta,\mathbf{s}}$ be a representation ideal with basis $\{x_i\}_{i \in \mathfrak{x}}$, and let $M$ be a finite-dimensional $H$-module. Then
\[
  \gamma_{\mathfrak{x}}(M) = A(M) + \max_{\lambda \in \Lambda_{\mathfrak{x}}} b_\lambda(M),
\]
where the maximum is understood to be $0$ if $\Lambda_{\mathfrak{x}} = \emptyset$.
\end{theorem}

\begin{proof}
Set $\chi = \chi_{\mathfrak{x}}$. Let $R_{0}$ be the additive subgroup of $r(H)$ spanned by all projective indecomposable modules and all string modules (including simple modules), and for each $\lambda \in \Lambda_{\mathfrak{x}}$, let $R_{\lambda}$ be spanned by $R_{0}$ together with all band modules $M_t(l,r,\lambda c_l)$ satisfying $t > s_{\mathfrak{x}}(\lambda)$. By Lemmas~\ref{lem:decomposition} and \ref{lem:special-decomposition}, $R_{0}$ and each $R_{\lambda}$ are subrings of $r(H)$.

We claim that $\chi$ is multiplicative on $R_{0}$ and on each $R_{\lambda}$. By bilinearity, it suffices to verify $\chi(XY) = \chi(X)\chi(Y)$ on non-projective basis elements. For a string module $X = \Omega^a V(l,r)$ and a band module $Y = M_t(l', r', \lambda c_{l'})$ with $t > s_{\mathfrak{x}}(\lambda)$, Lemma~\ref{lem:special-decomposition} ensures that all non-projective summands of $X \otimes Y$ are band modules of band index $t$ and normalized parameter $\lambda$, hence outside $I_{\Theta,\mathbf{s}}$. Lemma~\ref{lem:decomposition} together with \eqref{eq:s1} and \eqref{eq:s2} then gives $\chi(XY) = 2d_l d_{l'} = \chi(X)\chi(Y)$. The cases of two string modules and two band modules are verified similarly.

Decompose $M$ as $M = S + \sum_{i=1}^N B_i + J$, where $J \in I_{\Theta,\mathbf{s}}$, $S$ is the direct sum of all string (including simple) summands of $M$, $\lambda_1, \dots, \lambda_N \in \Lambda_{\mathfrak{x}}$ are distinct, and each $B_i$ is the direct sum of all band summands of $M$ outside $I_{\Theta,\mathbf{s}}$ with normalized parameter $\lambda_i$. By Lemma~\ref{lem:decomposition}, $B_i B_j$ is projective for all $i \neq j$. Thus, for every $m \geq 1$,
\begin{equation}\label{eq:decompasable}
  M^m \equiv S^m + \sum_{i=1}^N \bigl((S + B_i)^m - S^m\bigr) \pmod{I_{\Theta,\mathbf{s}}}.
\end{equation}
Since $\chi(S) = A(M)$, $\chi(B_i) = b_{\lambda_i}(M)$, and $S + B_i \in R_{\lambda_i}$, applying $\chi$ gives
\begin{equation}\label{eq:chi}
  \chi(M^m) = A(M)^m + \sum_{i=1}^N \Bigl(\bigl(A(M) + b_{\lambda_i}(M)\bigr)^m - A(M)^m\Bigr).
\end{equation}

Let $L = \max_{1 \le l \le n-1} 2d_l$ and $Q = A(M) + \max_{\lambda \in \Lambda_{\mathfrak{x}}} b_\lambda(M)$. For every indecomposable summand $U$ of $\operatorname{core}_{\mathfrak{x}}(M^m)$, we have $\chi(U) \le L \le L \dim_{\mathbf{k}} U$. Summing over all such summands and applying \eqref{eq:chi} yields $Q^m \le \chi(M^m) \le L c_m^{\mathfrak{x}}(M)$. Taking $m$-th roots and letting $m \to \infty$ gives $Q \le \gamma_{\mathfrak{x}}(M)$.

For the reverse inequality, \eqref{eq:decompasable} implies
\[
  c_m^{\mathfrak{x}}(M) = c_m^{\mathfrak{x}}(S) + \sum_{i=1}^N \bigl(c_m^{\mathfrak{x}}(S + B_i) - c_m^{\mathfrak{x}}(S)\bigr).
\]
By Propositions~\ref{pro:gamma invariant on D(H)} and \ref{pro:gamma-band-outside}, $\gamma_{\mathfrak{x}}(\Omega^a V(l,r)) = d_l$ and $\gamma_{\mathfrak{x}}(M_t(l, r, \lambda c_l)) = 2d_l$ for $t > s_{\mathfrak{x}}(\lambda)$. Recall from \cite[Theorem 1.50]{Modular representation theory} that $\gamma_{\mathfrak{x}}$ satisfies the inequality $\gamma_{\mathfrak{x}}(x+y) \le \gamma_{\mathfrak{x}}(x)+\gamma_{\mathfrak{x}}(y)$ for any non-negative elements $x,y $ in a representation ideal. Hence, when $N = 0$, we have $\gamma_{\mathfrak{x}}(M) = \gamma_{\mathfrak{x}}(S) \le A(M) = Q$. When $N > 0$, we obtain
\[
  c_m^{\mathfrak{x}}(M) \le \sum_{i=1}^N c_m^{\mathfrak{x}}(S + B_i) \le N \max_{1 \le i \le N} c_m^{\mathfrak{x}}(S + B_i),
\]
whence
\[
  \gamma_{\mathfrak{x}}(M) \le \max_{1 \le i \le N} \gamma_{\mathfrak{x}}(S + B_i) \le \gamma_{\mathfrak{x}}(S) + \max_{1 \le i \le N} \gamma_{\mathfrak{x}}(B_i) \le Q.
\]
Combining the two inequalities yields $\gamma_{\mathfrak{x}}(M) = Q = A(M) + \max_{\lambda \in \Lambda_{\mathfrak{x}}} b_\lambda(M)$.
\end{proof}

\begin{corollary}\label{cor:ring homomorphism}
Let $I_{\Theta,\mathbf{s}}$ be a representation ideal of $r(H)$ with basis $\{x_i\}_{i \in \mathfrak{x}}$. The following conditions are equivalent:
\begin{enumerate}
\item[(i)] $|\Lambda_{\mathfrak{x}}| \leq 1$.
\item[(ii)] $\gamma_{\mathfrak{x}} \colon r(H)_{\geq 0} \to \mathbb{R}_{\geq 0}$ is a unital semiring homomorphism.
\item[(iii)] $\gamma_{\mathfrak{x}} = \chi_{\mathfrak{x}}$ on $r(H)_{\geq 0}$.
\item[(iv)] $\gamma_{\mathfrak{x}}$ is additive on $r(H)_{\geq 0}$.
\item[(v)] $\gamma_{\mathfrak{x}}$ is multiplicative on $r(H)_{\geq 0}$.
\end{enumerate}
\end{corollary}

\begin{proof}
If $|\Lambda_{\mathfrak{x}}| \leq 1$, then Theorem~\ref{thm:gamma value} shows that $\gamma_{\mathfrak{x}}(x) = \chi_{\mathfrak{x}}(x)$ for all $x \in r(H)_{\geq 0}$, which implies that $\gamma_{\mathfrak{x}}$ is a unital semiring homomorphism. Thus (i) implies (ii), (iii), (iv), and (v). The implication (iii) $\Rightarrow$ (i) is immediate from Theorem~\ref{thm:gamma value}.

Conversely, suppose $|\Lambda_{\mathfrak{x}}| \geq 2$ and choose distinct elements $\lambda, \mu \in \Lambda_{\mathfrak{x}}$. Set $B = M_p(1,0,\lambda c_1)$ and $C = M_u(1,0,\mu c_1)$ with $p > s_{\mathfrak{x}}(\lambda)$ and $u > s_{\mathfrak{x}}(\mu)$. By Proposition~\ref{pro:gamma-band-outside}, $\gamma_{\mathfrak{x}}(B) = \gamma_{\mathfrak{x}}(C) = 2$. On the other hand, Theorem~\ref{thm:gamma value} gives $\gamma_{\mathfrak{x}}(B+C) = 2$, while Lemma~\ref{lem:special-decomposition} gives $\gamma_{\mathfrak{x}}(BC) = 0$. Therefore $\gamma_{\mathfrak{x}}(B+C) \neq \gamma_{\mathfrak{x}}(B) + \gamma_{\mathfrak{x}}(C)$ and $\gamma_{\mathfrak{x}}(BC) \neq \gamma_{\mathfrak{x}}(B)\gamma_{\mathfrak{x}}(C)$, so $\gamma_{\mathfrak{x}}$ fails to be additive, multiplicative, or a unital semiring homomorphism. This establishes (ii) $\Rightarrow$ (i), (iv) $\Rightarrow$ (i), and (v) $\Rightarrow$ (i).
\end{proof}

Recall that restriction from $H$-modules to $H_n(q)$-modules induces a unital ring homomorphism $\rho \colon r(H) \to r(H_n(q))$, given by $\rho(X) = \operatorname{Res}_{H_n(q)}^{H} X$. Using Theorem~\ref{thm:representation-ideals}, define the representation ideal $I_{u}$ of $r(H)$ (with basis $\{x_i\}_{i \in u}$) by
\[
  I_{u} := I_{\operatorname{proj}} \oplus \sum_{\eta \in \mathbf{k}} \mathbb{Z} \{ M_s(l,r,\eta) \mid 1 \leq l < n, \, r \in \mathbb{Z}_n, \, s \geq 1 \},
\]
and let $\gamma_{u}$ denote its associated gamma invariant.

\begin{theorem}\label{thm:compatibility-with-restriction}
For all $x \in r(H)_{\geq 0}$, we have
\[
  \gamma_{u}(x) = \gamma_{\operatorname{max}}^{\circ}(\rho(x)).
\]
Furthermore, $I_{u}$ is the unique representation ideal of $r(H)$ whose associated gamma invariant satisfies this identity on $r(H)_{\geq 0}$.
\end{theorem}

\begin{proof}
By definition of $I_{u}$, we have $\Lambda_{u} = \{\infty\}$, so Corollary~\ref{cor:ring homomorphism} implies that $\gamma_{u} \colon r(H)_{\geq 0} \to \mathbb{R}_{\geq 0}$ is a unital semiring homomorphism. Since both the restriction of $\rho$ to $r(H)_{\geq 0}$ and $\gamma_{\operatorname{max}}^{\circ}$ are unital semiring homomorphisms, their composition $\gamma_{\operatorname{max}}^{\circ} \circ \rho$ is also a unital semiring homomorphism.

For any $1 \leq l < n$, $r \in \mathbb{Z}_n$, and $a \in \mathbb{Z}$, Proposition~\ref{pro:gamma invariant on D(H)} and Lemma~\ref{lem:gamma invariant on Taft algebra} yield
\[
  \gamma_{u}(\Omega^a V(l,r)) = d_l = \gamma_{\operatorname{max}}^{\circ}\bigl(\operatorname{Res}_{H_n(q)}^{H}\Omega^a V(l,r)\bigr) = \gamma_{\operatorname{max}}^{\circ}\bigl(\rho(\Omega^a V(l,r))\bigr).
\]
If $X$ is an indecomposable projective $H$-module, then $X \in I_{u}$, so $\gamma_{u}(X) = 0$. By the Nichols--Zoeller theorem \cite{Hopf-Freeness}, restriction sends projective $H$-modules to projective $H_n(q)$-modules; since $I_{\operatorname{max}}^{\circ}$ is the projective ideal of $r(H_n(q))$, we have $\gamma_{u}(X) = 0 = \gamma_{\operatorname{max}}^{\circ}(\rho(X))$.

Now consider the band classes $M_s(l,r,\eta)$ for $1 \leq l < n$, $r \in \mathbb{Z}_n$, $s \geq 1$, and $\eta \in \overline{\mathbf{k}}$. By Lemma~\ref{lem:res-Ms},
\begin{equation}\label{eq:gamma-max-rho}
  \gamma_{\operatorname{max}}^{\circ}\bigl(\rho(M_s(l,r,\eta))\bigr) =
  \begin{cases}
    0, & \text{if } \eta \in \mathbf{k}, \\[2mm]
    2d_l, & \text{if } \eta = \infty.
  \end{cases}
\end{equation}
On the other hand, for any representation ideal $J$ of $r(H)$ with basis $\{x_i\}_{i \in \mathfrak{Y}}$ and gamma invariant $\gamma_{\mathfrak{Y}}$, Proposition~\ref{pro:gamma-band-outside} gives
\begin{equation}\label{eq:gamma-band}
  \gamma_{\mathfrak{Y}}(M_s(l,r,\eta)) =
  \begin{cases}
    0, & \text{if } M_s(l,r,\eta) \in J, \\[2mm]
    2d_l, & \text{if } M_s(l,r,\eta) \notin J.
  \end{cases}
\end{equation}
Taking $J = I_{u}$ shows that $\gamma_{u}$ agrees with $\gamma_{\operatorname{max}}^{\circ} \circ \rho$ on all band classes as well. Consequently, $\gamma_{u}(x) = \gamma_{\operatorname{max}}^{\circ}(\rho(x))$ for all $x \in r(H)_{\geq 0}$.

For uniqueness, suppose $\gamma_{\mathfrak{Y}}(x) = \gamma_{\operatorname{max}}^{\circ}(\rho(x))$ for all $x \in r(H)_{\geq 0}$. Comparing \eqref{eq:gamma-max-rho} and \eqref{eq:gamma-band} forces $M_s(l,r,\eta) \in J$ for all $\eta \in \mathbf{k}$ and $M_s(l,r,\infty) \notin J$. Since a representation ideal is uniquely determined by the band classes it contains (Theorem~\ref{thm:representation-ideals}), we conclude that $J = I_{u}$.
\end{proof}
 
\section{The gamma invariant of $\overline{U}_q$ and $\widetilde{U}_q$}\label{5}
In this section, we work over an algebraically closed field $\mathbf{k}$ with $\operatorname{char}(\mathbf{k}) = 0$. Our main objective is to determine the gamma invariants of the small quantum group $\overline{U}_q$ and the small quasi-quantum group $\widetilde{U}_q$, and to relate them to that of $D(H_n(q^2))$.

Let $q \in \mathbf{k}$ be a root of unity of order $|q| > 2$. Set $n = |q|$ if $|q|$ is odd, and $n = |q|/2$ if $|q|$ is even, so that $q^2$ is a primitive $n$-th root of unity. Assume further that $n > 2$ is an odd integer. Recall that the quantum enveloping algebra $U_q = U_q(\mathfrak{sl}_2)$ is generated by $E, F, K$, and $K^{-1}$ subject to the relations
\[
  KEK^{-1} = q^2 E, \quad KFK^{-1} = q^{-2} F, \quad [E, F] = \frac{K - K^{-1}}{q - q^{-1}}, \quad KK^{-1} = K^{-1}K = 1,
\]
with Hopf algebra structure given by
\begin{align*}
    \Delta(K) &= K \otimes K, & \Delta(E) &= E \otimes K + 1 \otimes E, & \Delta(F) &= F \otimes 1 + K^{-1} \otimes F, \\
    \varepsilon(K) &= 1, & \varepsilon(E) &= \varepsilon(F) = 0, \\
    S(K) &= K^{-1}, & S(E) &= -EK^{-1}, & S(F) &= -KF.
\end{align*}
The small quantum group is defined as the quotient Hopf algebra $\overline{U}_q = U_q / I$, where $I$ is the Hopf ideal generated by $E^n$, $F^n$, and $K^n - 1$. By \cite{Sun2025}, $\operatorname{mod}(\overline{U}_q)$ forms a monoidal full subcategory of $\operatorname{mod}(H_n(1, q^2))$, consisting precisely of those $H_n(1, q^2)$-modules $M$ satisfying $(b - c)M = 0$. Consequently, the finite-dimensional indecomposable left $\overline{U}_q$-modules are classified up to isomorphism as follows:
\begin{itemize}
    \item[(1)] \emph{Simple modules} $V_l := V\bigl(l, \frac{3n}{4} + (-1)^{l-1}\frac{n}{4} - \frac{l-1}{2}\bigr)$ for $1 \le l \le n$.
    \item[(2)] \emph{Non-simple projective modules} $P_l := P\bigl(l, \frac{3n}{4} + (-1)^{l-1}\frac{n}{4} - \frac{l-1}{2}\bigr)$ for $1 \le l < n$.
    \item[(3)] \emph{String modules} $\Omega^{\pm s} V_l$ for $s \ge 1$ and $1 \le l < n$.
    \item[(4)] \emph{Band modules} $M_s(l, \lambda c_l) := M_s\bigl(l, \frac{3n}{4} + (-1)^{l-1}\frac{n}{4} - \frac{l-1}{2}, \lambda c_l\bigr)$ for $1 \le l < n$, $s \ge 1$, and $\lambda \in \overline{\mathbf{k}} = \mathbf{k} \cup \{\infty\}$, where $c_l := q^{2(1-l)}(l)_{q^2}$.
\end{itemize}
The duals and tensor product decompositions of these modules follow directly from Lemmas~\ref{lem:duality_isomorphisms} and \ref{lem:decomposition}. We denote the representation ideals of $r(\overline{U}_q)$ by $\overline{I}$ to distinguish them from those of $r(D(H_n(q^2)))$; in particular, the projective ideal is $\overline{I}_{\operatorname{proj}} = \mathbb{Z}\{V_n, P_l \mid 1 \le l < n\}$.

\begin{theorem}\label{thm:representation-ideals-small quantum group}
Every representation ideal of $r(\overline{U}_q)$ takes the unique form
\[
  \overline{I}_{\Theta,\mathbf{s}} = \overline{I}_{\operatorname{proj}} \oplus \sum_{\lambda \in \Theta} \mathbb{Z} \{ M_t(l,\lambda c_l) \mid 1 \leq l < n, \, 1 \le t \le s_\lambda \},
\]
for some subset $\Theta \subseteq \overline{\mathbf{k}}$ and family $\mathbf{s} = (s_\lambda)_{\lambda \in \Theta}$ with $s_\lambda \in \mathbb{N} \cup \{\infty\}$, where $c_l = q^{2(1-l)}(l)_{q^2}$. In particular, the maximal representation ideal is
\[
  \overline{I}_{\operatorname{max}} = \mathbb{Z}\{V_n, P_l, M_s(l,\eta) \mid 1 \leq l < n, \, s \ge 1, \, \eta \in \overline{\mathbf{k}}\}.
\]
\end{theorem}

\begin{proof}
The proof is entirely analogous to those of Lemma~\ref{lem:special ideals} and Theorem~\ref{thm:representation-ideals}.
\end{proof}

Recall that $d_l = \sin(l\pi/n)/\sin(\pi/n)$. We next determine the gamma invariant $\overline{\gamma}_{\mathfrak{x}}$ of $r(\overline{U}_q)$ relative to an arbitrary representation ideal $\overline{I}_{\Theta,\mathbf{s}}$ with basis $\{x_i\}_{i \in \mathfrak{x}}$. For a finite-dimensional $\overline{U}_q$-module $M$, $1 \le l < n$, and $\lambda \in \overline{\mathbf{k}}$, let $m_l(M)$ and $n_l(M, \lambda)$ denote the total multiplicities in $M$ of the indecomposable summands $\Omega^a V_l$ ($a \in \mathbb{Z}$) and $M_t(l, \lambda c_l)$ ($t > s_{\mathfrak{x}}(\lambda)$), respectively. As before, define
\[
  A(M) := \sum_{l=1}^{n-1} m_l(M) d_l \qquad \text{and} \qquad b_\lambda(M) := 2\sum_{l=1}^{n-1} n_l(M, \lambda) d_l.
\]

\begin{theorem}\label{thm:gamma-values-small quantum group}
Let $M$ be a finite-dimensional $\overline{U}_q$-module. For all $1 \leq l < n$, $\lambda \in \Lambda_{\mathfrak{x}}$, $t > s_{\mathfrak{x}}(\lambda)$, and $s \in \mathbb{Z}$, we have
\[
  \overline{\gamma}_{\mathfrak{x}}(\Omega^s V_l) = d_l, \qquad
  \overline{\gamma}_{\mathfrak{x}}(M_t(l, \lambda c_l)) = 2d_l,
\]
and
\[
  \overline{\gamma}_{\mathfrak{x}}(M) = A(M) + \max_{\lambda \in \Lambda_{\mathfrak{x}}} b_\lambda(M),
\]
where the maximum is understood to be $0$ if $\Lambda_{\mathfrak{x}} = \emptyset$.
\end{theorem}

\begin{proof}
These formulas follow directly from Propositions~\ref{pro:gamma invariant on D(H)} and \ref{pro:gamma-band-outside}, together with Theorem~\ref{thm:gamma value}.
\end{proof}

We now turn to the small quasi-quantum group $\widetilde{U}_q$, following \cite{Sun2025} with $c = d = n$. Set $m = n^2$ and fix a primitive $m$-th root of unity $\mathbf{q} \in \mathbf{k}$. Let $q = \mathbf{q}^n$, so that $q$ is a primitive $n$-th root of unity. Set $\mathbf{m} = m^2 = n^4$ and fix a primitive $\mathbf{m}$-th root of unity $\xi_{\mathbf{m}} \in \mathbf{k}$ satisfying $\xi_{\mathbf{m}}^m = \mathbf{q}$.

The small quasi-quantum group is defined as the quotient algebra $\widetilde{U}_q = U_q / I'$, where $I'$ is the ideal of $U_q$ generated by $E^n$, $F^n$, and $K^m - 1$. Note that $\dim_{\mathbf{k}}(\widetilde{U}_q) = n^4$, and the group algebra $\mathbf{k}G$ of the cyclic group $G = \langle K \rangle \cong \mathbb{Z}_m$ is a subalgebra of $\widetilde{U}_q$. For each $g = K^t \in G$ ($0 \le t < m$), define the character $\chi_g \colon G \to \mathbf{k}^*$ by $\chi_g(K^r) = \mathbf{q}^{tr}$ ($0 \le r < m$), and let
\[
  1_g := \frac{1}{m} \sum_{h \in G} \chi_g(h) h \in \mathbf{k}G
\]
be the corresponding primitive idempotent.

To equip $\widetilde{U}_q$ with its quasi-Hopf algebra structure, define maps $\Upsilon, \mathbf{F}_1, \mathbf{F}_2 \colon G \to \mathbf{k}^*$, $\Phi_1, \Phi_2 \colon G \times G \to \mathbf{k}^*$, and $\phi_n \colon G \times G \times G \to \mathbf{k}^*$ for $0 \le s, t, r < m$ by
\begin{align*}
    \Upsilon(K^s) &= \xi_{\mathbf{m}}^{-n s m}, & \phi_n(K^s, K^t, K^r) &= \mathbf{q}^{n r \left[\frac{s+t}{m}\right]}, \\
    \Phi_1(K^s, K^r) &= \xi_{\mathbf{m}}^{n r \varphi_{11}(K^s)}, & \Phi_2(K^s, K^r) &= \xi_{\mathbf{m}}^{n r \varphi_{21}(K^s)}, \\
    \mathbf{F}_1(K^s) &= \xi_{\mathbf{m}}^{-n(s-2n)\varphi_{11}(K^s)}, & \mathbf{F}_2(K^s) &= \xi_{\mathbf{m}}^{-n(s+2n)\varphi_{21}(K^s)},
\end{align*}
where $\varphi_{11}(K^s) = \overline{(s - 2n)} - (s - 2n)$, $\varphi_{21}(K^s) = \overline{(s + 2n)} - (s + 2n)$, and $\overline{(s \pm 2n)}$ denotes the remainder of $s \pm 2n$ modulo $m$.

With these maps, $\widetilde{U}_q$ becomes a quasi-Hopf algebra whose comultiplication $\Delta$ and counit $\varepsilon$ are determined by
\begin{align*}
    \Delta(E) &= \sum_{f,g \in G} \Phi_1(f,g) E 1_f \otimes 1_g + K \otimes E, & \varepsilon(E) &= 0, \\
    \Delta(F) &= \sum_{f,g \in G} \Phi_2(f,g) \chi_g(K) F 1_f \otimes 1_g + 1 \otimes F, & \varepsilon(F) &= 0, \\
    \Delta(K) &= K \otimes K, & \varepsilon(K) &= 1.
\end{align*}
The associator is $\Phi_n = \sum_{f,g,h \in G} \phi_n(f,g,h) (1_f \otimes 1_g \otimes 1_h)$, and the antipode $(S, \alpha, 1)$ is given by $\alpha = \sum_{g \in G} \Upsilon(g) 1_g$ together with
\[
  S(E) = \sum_{g \in G} \mathbf{F}_1(g) E 1_g, \quad
  S(F) = \chi^{-1}(K) \sum_{g \in G} \chi_g(K) \mathbf{F}_2(g) F 1_g, \quad
  S(K) = K^{-1}.
\]

By \cite[Theorem~3.10 and Corollary~3.9]{Sun2025}, a complete set of pairwise non-isomorphic indecomposable $\widetilde{U}_q$-modules consists of:
\begin{enumerate}
    \item[(1)] the indecomposable $\overline{U}_q$-modules $V_l$, $P_t$, $\Omega^{\pm s} V_t$, and $M_s(t, \eta)$ for $1 \le l \le n$, $1 \le t \le n-1$, $s \ge 1$, and $\eta \in \overline{\mathbf{k}}$, viewed as $\widetilde{U}_q$-modules via the canonical algebra epimorphism $\widetilde{U}_q \twoheadrightarrow \overline{U}_q$;
    \item[(2)] the simple projective $\widetilde{U}_q$-modules $\mathbf{V}(t, r)$ for $1 \le t \le n-1$ and $r \in \mathbb{Z}_n$.
\end{enumerate}

Moreover, $r(\overline{U}_q)$ is a subring of $r(\widetilde{U}_q)$ by \cite[Remark~4.1]{Sun2025}, so the tensor product decompositions of $\overline{U}_q$-modules over $\widetilde{U}_q$ coincide with those over $\overline{U}_q$. Let $\mathcal{V} := \{ \mathbf{V}(t, r) \mid 1 \le t \le n-1, \, r \in \mathbb{Z}_n \}$, and denote the representation ideals of $r(\widetilde{U}_q)$ by $\widetilde{I}_{\Theta,\mathbf{s}}$. Since each $\mathbf{V}(t, r)$ is simple and projective, the representation ideals of $r(\widetilde{U}_q)$ are precisely
\[
  \widetilde{I}_{\Theta,\mathbf{s}} = \mathbb{Z}\mathcal{V} \oplus \overline{I}_{\Theta,\mathbf{s}}.
\]
By the same argument as in Theorem~\ref{thm:gamma-values-small quantum group}, the gamma value of any finite-dimensional $\widetilde{U}_q$-module $M$ relative to $\widetilde{I}_{\Theta,\mathbf{s}}$ (with basis $\{x_i\}_{i \in \mathfrak{x}}$) is given by
\[
  \widetilde{\gamma}_{\mathfrak{x}}(M) = A(M) + \max_{\lambda \in \Lambda_{\mathfrak{x}}} b_\lambda(M),
\]
where the maximum is understood to be $0$ if $\Lambda_{\mathfrak{x}} = \emptyset$.



\begin{thebibliography}{99}
\bibitem{Auslander1}
M. Auslander, I. Reiten, S. Smalø, Representation theory of Artin algebras, Cambridge Studies in Advanced Mathematics 36 (1994).
\bibitem{Andruskiewitsch-Bagio-Flora-Flores}
N. Andruskiewitsch, D. Bagio, S. Della Flora, D. Fl\^{o}res, The Green Ring of a Restricted Enveloping Algebra in Characteristic 2, Algebr. Represent. Theory 29 (2026), 1179-1208.
\bibitem{Modular representation theory}
D. Benson, Modular representation theory and commutative Banach algebras, Mem. Amer. Math. Soc. 298 (2024), no. 1488.
\bibitem{Benson-Carlson}
D. Benson, J. Carlson, Nilpotent elements in the Green ring, J. Algebra 104(2) (1986), 329-350.
\bibitem{non-projective part}
D. Benson and P. Symonds, The non-projective part of the tensor powers of a module, J. London Math. Soc. (2) 101 (2020), 828-856.
\bibitem{Chen-algebra}
H. Chen, A class of noncommutative and noncocommutative Hopf algebras: the quantum version, Commun. Algebra 27(10) (1999), 5011-5032.
\bibitem{Chen-class}
H. Chen, Representations of a class of Drinfeld's doubles, Commun. Algebra 33 (2005), 2809-2825.
\bibitem{Chen-DH4}
H. Chen, The Green ring of Drinfeld double $D(H_{4})$, Algebr. Represent. Theory 17 (2014), 1457-1483.
\bibitem{Chen-decomposition}
H. Chen, H. S. E. Mohammed, H. Sun, Indecomposable decomposition of tensor products of modules over Drinfeld doubles of Taft algebras, J. Pure Appl. Algebra 221 (2017), 2752-2790.
\bibitem{Chen-Taft algebras}
H. Chen, F. Van Oystaeyen, Y. Zhang, The Green rings of Taft algebras, Proc. Amer. Math. Soc. 142 (2014), 765-775.
\bibitem{Cibils Quiver}
C. Cibils, A Quiver Quantum Group, Commun. Math. Phys. 157 (1993), 459-477.
\bibitem{Hall-Upadhyay}
J. Hall, A. Upadhyay, Ordinary and modular properties of twisted Foulkes modules, J. Algebra 692 (2026), 484-518.
\bibitem{Kassel-QuantumGroups}
C. Kassel, Quantum Groups, Graduate Texts in Mathematics 155 (1995).
\bibitem{Krop-Radford}
L. Krop, D. Radford, Representations of pointed Hopf algebras and their Drinfel'd quantum doubles, J. Algebra 321(9) (2009), 2567-2603.
\bibitem{Kua-Lim}
M. Kua, K. Lim, Tensor Product and the Stable Green Ring of the Symmetric Group Algebra $F\mathfrak{S}_p$, arXiv preprint arXiv:2603.11533 (2026).
\bibitem{Li1}
L. Li, Y. Zhang, The Green rings of the generalized Taft Hopf algebras, Contemporary Mathematics 585 (2013), 275-288.
\bibitem{Hopf-action}
S. Montgomery, Hopf algebras and their actions on rings, CBMS series in Math. 82 (1993).
\bibitem{Hopf-Freeness}
W. D. Nichols, M. B. Zoeller, A Hopf Algebra Freeness Theorem, Amer. J. Math. 111 (1989), 381-385.
\bibitem{Sun2025}
H. Sun, H. Chen, Y. Zhang, Representations of the small quasi-quantum group, J. Algebra 673 (2025), 188-221.
\bibitem{Sun-Mohammed-Lin-Chen}
H. Sun, H. Mohammed, W. Lin, H. Chen, Green rings of Drinfeld doubles of Taft algebras, Commun. Algebra 48(9) (2020), 3933-3947.
\bibitem{Taft-antipode} 
E. Taft, The order of the antipode of finite-dimensional Hopf algebra, Proc. Natl. Acad. Sci. USA 68(11) (1971), 2631-2633.
\bibitem{Upadhyay}
A. Upadhyay, The Benson-Symonds invariant for ordinary and signed permutation modules, J. Algebra 585 (2021), 637-655.
\bibitem{Wang-Li-Zhang}
Z. Wang, L. Li, Y. Zhang, Green Rings of Pointed Rank One Hopf algebras of Nilpotent Type, Algebras and Representation Theory 17 (2014), 1901-1924.
\bibitem{Wang1}
Z. Wang, L. Li, Y. Zhang, Bilinear forms on the Green rings of finite dimensional Hopf algebras, Algebr. Represent. Theory 22 (2019), 1569-1598.
\bibitem{gamma invariants}
X. Zhang, L. Li, Y. Zhang, Notes on gamma invariants of finite dimensional Hopf algebras, arXiv preprint arXiv:2606.09069 (2026).
\end{thebibliography}
\end{document}